\documentclass[10pt]{article}
\usepackage[T1]{fontenc}
\usepackage{lmodern}
\usepackage{amsmath,amssymb,amsthm,mathtools,booktabs,array,graphicx,tikz,xcolor}
\usepackage{adjustbox}
\usepackage{flafter,needspace,float}
\usepackage{cite}
\usepackage[hidelinks,unicode,bookmarksnumbered]{hyperref}
\usetikzlibrary{arrows.meta,calc,positioning,patterns,decorations.pathreplacing}
\definecolor{petrol}{RGB}{33,89,98}
\definecolor{brick}{RGB}{143,71,45}
\definecolor{slate}{RGB}{73,91,124}
\definecolor{plum}{RGB}{109,82,117}
\tikzset{every picture/.style={font=\footnotesize,>=Stealth},
	every node/.append style={text=black}}

\newtheorem{theorem}{Theorem}[section]
\newtheorem{conjecture}[theorem]{Conjecture}
\newtheorem{proposition}[theorem]{Proposition}
\newtheorem{lemma}[theorem]{Lemma}
\newtheorem{corollary}[theorem]{Corollary}
\theoremstyle{definition}
\newtheorem{definition}[theorem]{Definition}
\newtheorem{example}[theorem]{Example}
\theoremstyle{remark}

\newcommand{\Z}{\mathbb Z}

\newcommand{\supp}{\operatorname{supp}}

\numberwithin{equation}{section}
\AtBeginDocument{\frenchspacing}
\newcommand{\runningtitle}{Hall--Littlewood functions for CMPP partitions}
\title{Hall--Littlewood functions for CMPP partitions}
\author{Xiangyu Ding}
\date{}
\hypersetup{pdftitle={Hall--Littlewood functions for CMPP partitions},pdfauthor={Xiangyu Ding}}
\begin{document}
\pagestyle{myheadings}
\markboth{\runningtitle}{\runningtitle}
\maketitle
	\begin{abstract}
		Recently, Capparelli, Meurman, Primc and Primc (CMPP) and later Primc generalized Gordon's partition theorem to colored frequency arrays and proposed three families of product conjectures.  
		Kanade,  Russell,  Tsuchioka and   Warnaar (KRTW)  later  conjectured  that these partition generating functions  are 
		closely related to Hall--Littlewood functions. In this paper, 
		we use  the  RSK  algorithm to encode CMPP partitions  after converting them into interval multisets and then glue two copies of the corresponding strip  to obtain a cylinder.  We prove  KRTW's endpoint Hall--Littlewood conjectures by 	applying the periodic column RSK correspondence of Imamura, Mucciconi, Sasamoto and Scrimshaw.
\end{abstract}
\begin{quotation}
\end{quotation}

\section{Introduction}\label{sec:intro-section}
	\label{sec:intro-arrays}\label{sec:intro-conjectures}\label{sec:intro-main}
	
   We begin with  Gordon's beautiful and profound partition  theorem. A partition is a weakly decreasing sequence $\lambda=(\lambda_1,\lambda_2,\ldots)$ of nonnegative integers with finitely many positive terms. Let $f_i(\lambda)$ denote the frequency (multiplicity) of the part $i\ge1$. Write $|\lambda|=\sum_i\lambda_i$ and $\ell(\lambda)=\sum_{i\ge1}f_i(\lambda)$. For integers $k\ge1$, $0\le a\le k$  and $N\ge0$, let  $\mathcal A_{k,a}(N)$ be the set of partitions of $N$ into parts not congruent to  $0,\pm(a+1)$ modulo $2k+3$ and $\mathcal B_{k,a}(N)$ be the set of partitions of $N$ satisfying
	\[
	f_1(\lambda)\le a,\qquad
	f_i(\lambda)+f_{i+1}(\lambda)\le k\quad(i\ge1).
	\]
	Gordon's theorem \cite{Gordon} identifies  $|\mathcal A_{k,a}(N)|$ with $|\mathcal B_{k,a}(N)|$. Andrews later gave an explicit multiple series for the corresponding generating function \cite{AndrewsAG}:
	\begin{align}
		\sum_{N_1\ge\cdots\ge N_k\ge0}
		\frac{{q^{N_1^2+\cdots+N_k^2+N_{a+1}+\cdots+N_k}}}
		{\prod_{j=1}^{k}(q;q)_{N_j-N_{j+1}}}=
		\frac{(q^{a+1},q^{2k+2-a},q^{2k+3};q^{2k+3})_\infty}
		{(q;q)_\infty}, \label{eq:intro-andrews} 
	\end{align}
	where $N_{k+1}=0$. We use the notation 
	\begin{align*}
		&(x;q)_m=\prod_{j=0}^{m-1}(1-xq^j), \qquad
		(x;q)_\infty=\prod_{j\ge0}(1-xq^j),\\
		&{(x_1,\ldots,x_n;q)_\infty}=(x_{1};q)_\infty\cdots (x_{n};q)_\infty.
	\end{align*}
	
	
	 Capparelli, Meurman, Primc and Primc, and later Primc, extended Gordon's theorem by considering paths on three types of arrays \cite{CMPP,Primc}. The arrays are made up of $f_i^{c}(\lambda)$, denoting the frequency of part  $i$ with colour $c$. Their generating functions are conjectured to be products. We follow the conventions of Kanade, Russell, Tsuchioka and Warnaar  (KRTW), who associate the three families with affine Lie algebras $A_{2n}^{(2)}$, $C_n^{(1)}$ and $D_{n+1}^{(2)}$, abbreviated as types $A,C,D$, respectively  \cite[Sections~1 and~4]{KRTW}.

\begin{figure}[htbp]
		\centering
		\begin{adjustbox}{max width=\linewidth}%
		\begin{tikzpicture}[x=.84cm,y=.74cm,font=\footnotesize]
			\foreach \r in {1,...,3}{
				\foreach \i in {-1,...,6}{
					\pgfmathtruncatemacro{\parity}{mod(\r+\i,2)}
					\ifnum\parity=1
					\pgfmathtruncatemacro{\inext}{\i+1}
					\ifnum\inext<7
					\draw[gray!32]
					(\i,\r)--(\inext,\r+1);
					\fi
					\pgfmathtruncatemacro{\inext}{\i-1}
					\ifnum\inext>-2
					\draw[gray!32]
					(\i,\r)--(\inext,\r+1);
					\fi
					\fi
				}
			}
			
			\draw[petrol,line width=1.5pt]
			(0,1)--(1,2)--(2,3)--(3,4);
			
			\foreach \r in {1,...,4}{
				\node[left] at (-1.65,\r) {$r=\r$};
				\foreach \i in {1,...,6}{
					\pgfmathtruncatemacro{\parity}{mod(\r+\i,2)}
					\ifnum\parity=1
					\node[fill=white,inner sep=2pt]
					at (\i,\r) {$F(\r,\i)$};
					\fi
				}
				\node at (6.65,\r) {$\cdots$};
			}
			
			\node[draw,fill=white,inner sep=3pt]
			at (0,1) {$k_0$};
			\foreach \r/\c in {2/1,4/2}{
				\node[draw,fill=white,inner sep=3pt]
				at (-1,\r) {$k_{\c}$};
			}
			\node[fill=white,inner sep=2pt]
			at (0,3) {$0$};
			
			\foreach \i in {-1,0,...,6}{
				\node[below] at (\i,.45) {$\i$};
			}
			\node[left] at (-1.65,.45) {$i$};
		\end{tikzpicture}%
		\end{adjustbox}
		\caption{A CMPP frequency array of type $A_4^{(2)}$.}
		\label{fig:intro-figcmppA}
	\end{figure}
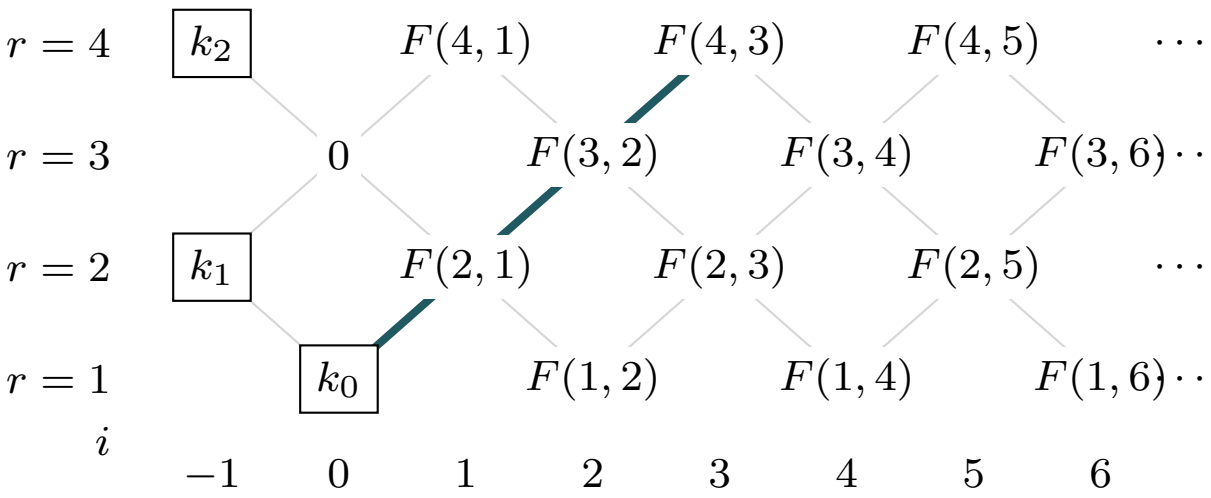

	Fix a vector $\mathbf k=(k_0,\ldots,k_n)$ of nonnegative integers and put
	$k=\sum_{c=0}^n k_c$. The rows of an array are numbered from the bottom by
	$r=1,\ldots,L$. At each allowed vertex $(r,i)$, the
	entry $F(r,i)$ is the frequency of the part of size $i$ represented in row $r$
	for positive size $i$ while the entries are boundary values for columns $i=-1,0$. Only
	finitely many such entries are nonzero. 	See Figure \ref{fig:intro-figcmppA} 
	for the array of type $A$.

	For types $C$ and $D$, the arrays are row-symmetrical and can be found in $(a')$ and $(b')$ of \cite[Section~4]{KRTW}. 	
	Throughout this paper, $n\ge1$ in types $A,C$ and $n\ge2$ in
	type $D$.
	Allowed vertices have $i\ge-1$ and satisfy the parity conditions in the table below. Unspecified boundary entries with $i\le0$ are zero.
	\begin{center}
		\small
		\begin{tabular}{@{}ccll@{}}
			\toprule
			Type & $L$ & $r+i$ & Boundary entries\\
			\midrule
			$A_{2n}^{(2)}$ & $2n$ & odd &
			$F(1,0)=k_0$, $F(2c,-1)=k_c$ $(1\le c\le n)$\\
			$C_n^{(1)}$ & $2n+1$ & even &
			$F(2c+1,-1)=k_c$ $(0\le c\le n)$\\
			$D_{n+1}^{(2)}$ & $2n-1$ & odd &
			$F(1,0)=k_0$, $F(2n-1,0)=k_n$,\\[-2pt]
			&&&$F(2c,-1)=k_c$ $(1\le c<n)$\\
			\bottomrule
		\end{tabular}
	\end{center}
	
	A \emph{path} on
	an array is a sequence $((r,i_r))_{r=1}^L$ of allowed
	vertices with $|i_{r+1}-i_r|=1$. An array
	is \emph{admissible} if
	\begin{equation}\label{eq:mod-admissible}
		\sum_{r=1}^L F(r,i_r)\le k
		\qquad\text{for every path}.
	\end{equation}
	The corresponding coloured partition $\lambda$ has statistics
	\begin{equation*}
		\ell(\lambda)=\sum_{r=1}^L\sum_{i>0}F(r,i),\qquad
		|\lambda|=\sum_{r=1}^L\sum_{i>0}iF(r,i).
	\end{equation*}
	The boundary entries are not parts and are excluded from both statistics. Write
	$$Z^X_{\mathbf k}(z,q)=\sum_\lambda z^{\ell(\lambda)}q^{|\lambda|},$$
	where $X=A,C,D$ and the sum ranges over the partitions represented by admissible arrays of type $X$.  The
	\emph{endpoint boundaries} are $(k,0^n)$ and $(0^n,k)$, with $0^n$
	denoting a string of $n$ zeros.
	
	\begingroup\setlength{\emergencystretch}{2em}
In Figure~\ref{fig:intro-figcmppA}, the admissibility condition for the  path $k_0,\allowbreak F(2,1),\allowbreak F(3,2),\allowbreak F(4,3)$ is
	\[
	k_0+F(2,1)+F(3,2)+F(4,3)\le k_0+k_1+k_2.
	\]
\endgroup
	For $A_2^{(2)}$, there are only two rows. Writing $f_i$ for the frequency of the part $i$, the paths give precisely
	\[
	f_1\le k_1,\qquad f_i+f_{i+1}\le k_0+k_1\quad(i\ge1),
	\]
	so for $k_0+k_1\ge1$, $Z^A_{k_0,k_1}$ is the generating function for $\mathcal B_{k_0+k_1,k_1}$ \cite{KRTW}, {in agreement with Gordon's theorem. Here $\mathcal B_{k,a}=\bigcup_{N\ge0}\mathcal B_{k,a}(N)$}.
	
	For the three families, put $\gamma_i=k_i+\cdots+k_n$ for $1\le i\le n$, and write
	\[
	\theta(x;p)=(x;p)_\infty(p/x;p)_\infty,\qquad
	\theta(x_1,\ldots,x_m;p)=\prod_{j=1}^m\theta(x_j;p).
	\]
	CMPP's product conjectures in the formulation of KRTW are as follows.	
	\begin{conjecture} \label{conj:intro-productconj}
		Let $\mathbf k$ and $k$ be as above, with $n\ge1$ for $A,C$ and $n\ge2$ for $D$. Then
		\begin{align}
			Z^A_{\mathbf k}(1,q)
			&=\frac{(q^{2k+2n+1};q^{2k+2n+1})_\infty^n}{(q;q)_\infty^n}
			\prod_{i=1}^n\theta(q^{\gamma_i+n-i+1};q^{2k+2n+1})\notag\\
			&\quad\times\prod_{1\le i<j\le n}
			\theta(q^{\gamma_i-\gamma_j-i+j},q^{\gamma_i+\gamma_j+2n-i-j+2};q^{2k+2n+1}),\label{eq:intro-conjA}\\
			Z^C_{\mathbf k}(1,q)
			&=\frac{(q^{k+n+1};q^{2k+2n+2})_\infty
				(q^{2k+2n+2};q^{2k+2n+2})_\infty^{n}}
			{(q;q^2)_\infty(q;q)_\infty^n}
			\prod_{i=1}^n\theta(q^{\gamma_i+n-i+1};q^{k+n+1})\notag\\
			&\quad\times\prod_{1\le i<j\le n}
			\theta(q^{\gamma_i-\gamma_j-i+j},q^{\gamma_i+\gamma_j+2n-i-j+2};q^{2k+2n+2}),\label{eq:intro-conjC}\\
			Z^D_{\mathbf k}(1,q)
			&=\frac{(q^{2k+2n};q^{2k+2n})_\infty^n}
			{(q^2;q^2)_\infty(q;q)_\infty^{n-1}}
			\prod_{1\le i<j\le n}
			\theta(q^{\gamma_i-\gamma_j-i+j},q^{\gamma_i+\gamma_j+2n-i-j+1};q^{2k+2n}).\label{eq:intro-conjD}
		\end{align}
	\end{conjecture}
	
	These are Conjectures~1.2, 4.1 and~4.2 of \cite{KRTW}, respectively.
	The first two originate in \cite[Conjectures~4.1 and~3.3]{CMPP}{. The third} develops Primc's prediction of a product with modulus $2k+2n$ \cite[Conjecture~2.1]{Primc}.   At an endpoint, the vector $(\gamma_1,\ldots,\gamma_n)$ is either $(0^n)$ or $(k^n)$.
	
	The three product expressions also have a common interpretation in representation theory. We recall the notation to make the normalizations explicit. For an affine Lie algebra, let $\alpha_0,\ldots,\alpha_n$ be the simple roots, $\alpha_i^\vee$ the simple coroots, and $\Lambda_i$ the fundamental weights, with $\langle\alpha_i^\vee,\Lambda_j\rangle=\delta_{ij}$. A dominant integral highest weight $\Lambda$ determines an integrable highest-weight module $L(\Lambda)$. Its normalized character is
	\[
	\chi_{\Lambda}:=e^{-\Lambda}\operatorname{ch}L(\Lambda)
	=\sum_{\beta\in Q_+}\dim L(\Lambda)_{\Lambda-\beta}\,e^{-\beta},
	\qquad Q_+=\sum_{i=0}^n\Z_{\ge0}\alpha_i,
	\]
	where $L(\Lambda)_{\Lambda-\beta}$ is the corresponding weight space. The Weyl--Kac formula expresses this character using the affine Weyl group and root multiplicities \cite[Chapter~10]{Kac}.
	
	We use the same root numbering and character specializations $\phi_X$ from \cite[Section~2]{KRTW}. In the following table, $\Lambda^X(\mathbf k)$ is a dominant integral highest weight, and $\phi_X$ sends $e^{-\alpha_i}$ to $-1$ at the   listed root indices  and to $q$ at the others.   Only the $C$ specialization is principal and $C_1^{(1)}$ is identified with $A_1^{(1)}$.
	\begin{equation*}
		\begin{array}{c|c|c}
			X&\Lambda^X(\mathbf k)&\{i:\phi_X(e^{-\alpha_i})=-1\}\\\hline
			A&2k_0\Lambda_0+\sum_{i=1}^n k_i\Lambda_i&\{0\}\\
			C&\sum_{i=0}^n k_i\Lambda_i&\varnothing\\
			D&2k_0\Lambda_0+\sum_{i=1}^{n-1}k_i\Lambda_i+2k_n\Lambda_n&\{0,n\}
		\end{array}
	\end{equation*}
	KRTW evaluate $\phi_X(\chi_{\Lambda^X(\mathbf k)})$ as the right sides of \eqref{eq:intro-conjA}, \eqref{eq:intro-conjC} and \eqref{eq:intro-conjD}{, as given in their equations}~(1.5), (2.4), (2.5) and Appendix~A.
	Thus the common character form of Conjecture~\ref{conj:intro-productconj} is
	\begin{equation}\label{eq:intro-characterconj}
		Z^X_{\mathbf k}(1,q)=\phi_X(\chi_{\Lambda^X(\mathbf k)}).
	\end{equation}
	
	Some cases were known before the present argument. Primc and Trup\v{c}evi\'c proved the required combinatorial basis for $L(k\Lambda_0)$ in type $C_n^{(1)}$ \cite{PT}, establishing the corresponding endpoint character formula. KRTW's Propositions~3.1 and~4.8 prove the bivariate endpoint formulas when $k=1$ and the type $C$ endpoint formula at $z=1$ \cite{KRTW}. Russell obtained bivariate series and {descriptions by cylindric partitions} in the $k=1$ cases \cite{Russell}.
	{Ding has proved the type $C_n^{(1)}$ character formula for arbitrary nonnegative boundary data and every $n\ge1$, with $C_1^{(1)}$ interpreted as $A_1^{(1)}$ \cite{DingCMPP}. }
	
	KRTW noticed that Hall--Littlewood functions also give formulations of the CMPP conjectures in terms of symmetric functions \cite{KRTW}. Here we use Macdonald's $P$-normalization of Hall--Littlewood functions.
	
	\begin{definition}\label{def:intro-hl-definition}
		Let $m\ge1$ and let $\lambda$ be a partition with $\ell(\lambda)\le m$. Pad $\lambda$ with zeros to attain $m$ parts, put
		$m_r(\lambda)=\#\{i\in\{1,\ldots,m\}:\lambda_i=r\}$ for $r\ge0$, and set
		\[
		v_\lambda^{(m)}(t)
		=\prod_{r\ge0}\prod_{j=1}^{m_r(\lambda)}\frac{1-t^j}{1-t}.
		\]
		In Macdonald's normalization \cite[Chapter~III, \S2]{Macdonald},
		\begin{equation}\label{eq:intro-hl-definition-formula}
			P_\lambda(x_1,\ldots,x_m;t)
			=\frac{1}{v_\lambda^{(m)}(t)}
			\sum_{w\in S_m}w\bigg(
			x_1^{\lambda_1}\cdots x_m^{\lambda_m}
			\prod_{1\le i<j\le m}\frac{x_i-tx_j}{x_i-x_j}
			\bigg),
		\end{equation}
		\begingroup\setlength{\emergencystretch}{2em}
where $S_m$ acts by permuting the variables in $X=(x_{1},\allowbreak \ldots ,x_{m})$. Set $P_\lambda(x_1,\allowbreak\ldots,x_m;t)=0$ when $\ell(\lambda)>m$. The expression in \eqref{eq:intro-hl-definition-formula} is a symmetric polynomial in $\Z[t,x_1,\allowbreak\ldots,x_m]$ and satisfies
		\[
		P_\lambda(x_1,\ldots,x_m,0;t)
		=P_\lambda(x_1,\ldots,x_m;t).
		\]
\endgroup
	\end{definition}
	We write $P_\lambda[X;t]$ for the stable symmetric function with alphabet $X$, allowing infinite alphabets.
	The parameter $t$ interpolates between the Schur functions $s_\lambda$ and monomial symmetric functions $m_\lambda$.
	$P_\lambda(X;1)=m_\lambda(X)$ and $P_\lambda(X;0)=s_\lambda(X) $ \cite[Chapter~III, \S2]{Macdonald}. The parameter used in this paper is $t=q^R$, with $R$ one less than the number of array rows $L$. Here $R$ also serves as the width of the path strip introduced in Section~\ref{sec:cylinder}.
	
	The following identities were proposed in \cite[Conjectures~1.4 and~4.7]{KRTW}.
	
	\begin{theorem}\label{thm:mod-endpoints}
		For   every integer $k\ge0$,
		\begin{equation}\label{eq:mod-endpoint}
			Z^X_{\mathbf k}(z,q)
			=\sum_{\nu_1\le k}(zq^\sigma)^{|\nu|}
			P_{2\nu}(1,q,q^2,\ldots;q^R),
		\end{equation}
		where $\nu$ ranges over partitions, $2\nu=(2\nu_1,2\nu_2,\ldots)$,
		and
		\begin{equation}\label{eq:mod-parameters}
			\begin{array}{c|c|cc}
				X&\mathbf k&R&\sigma\\\hline
				A&(0^n,k)&2n-1&1\\
				A&(k,0^n)&2n-1&2\\
				C&(k,0^n)\text{ or }(0^n,k)&2n&1\\
				D&(k,0^n)\text{ or }(0^n,k)&2n-2&2.
			\end{array}
		\end{equation}
	\end{theorem}
	
	The proof of Theorem~\ref{thm:mod-endpoints} is given in Section~\ref{sec:application}. The product evaluations of Griffin, Ono and Warnaar \cite[Theorems~1.1--1.3]{GOW} further give the following consequence.
	
	\begin{corollary}\label{cor:intro-endpointproducts}
		Conjecture~\ref{conj:intro-productconj} and \eqref{eq:intro-characterconj} hold when $\mathbf k=(0^{n},k)$ or $(k,0^{n})$. 
	\end{corollary}
	
	Theorem~\ref{thm:mod-endpoints} comes from a refinement before imposing the bound $\nu_1\le k$. To state this refinement, take an integer $R\ge1$ and consider finite multisets
	\begin{align}\label{eq:interval}
		I=\{[A,B]\}, \qquad A,B\in\Z,\quad 0\le A\le B\le A+R,
	\end{align}
	where $[A,B]=\{A,A+1,\ldots,B\}$. Let $\#I$ denote the number of intervals, including multiplicities. Order these occurrences by increasing $A$, and by decreasing $B$ when $A$ is fixed, as in \eqref{eq:int-ordering} and \eqref{eq:int-biword}. We then apply RSK insertion to the resulting word of entries $-B$ and denote the resulting tableau shape by $\nu(I)$ \cite[Section~2]{Knuth}.   Section~\ref{sec:intervals} explains this construction  and relates it to Greene's theorem. {We then join two copies of the arrays to obtain a cylinder and apply the correspondence for cylindrical environments of Imamura, Mucciconi, Sasamoto and Scrimshaw (IMSS)} to obtain a refinement of Theorem~\ref{thm:mod-endpoints}.
	
	\begin{theorem} \label{thm:intro-fixedshape}
		Let {$R\ge1$ be an integer}, let {$I$ range over the finite interval multisets} satisfying \eqref{eq:interval}, and let $\sigma\in\{1,2\}$. For every partition $\nu$,
		\begin{equation}\label{eq:intro-fixedshapegf}
			\sum_{\substack{I,\ \nu(I)=\nu}}
			z^{\#I}q^{\sum_{[A,B]\in I}(A+B+\sigma)}
			=(zq^\sigma)^{|\nu|}P_{2\nu}(1,q,q^2,\ldots;q^R).
		\end{equation}
	\end{theorem}
	
	For CMPP's endpoint cases, each vertex with positive frequency corresponds to an interval, and its frequency becomes the multiplicity of that interval. Admissibility is then equivalent to $\nu_1(I)\le k$. Summing \eqref{eq:intro-fixedshapegf} over those shapes proves Theorem~\ref{thm:mod-endpoints}.
	
	The case $R=1$ connects the result directly to the classical Andrews--Gordon series. Define the conjugate partition by $\nu'_j=\#\{i:\nu_i\ge j\}$, write $N_j=\nu'_j$, and put $n(\nu)=\sum_{i\ge1}(i-1)\nu_i$. Macdonald's principal specialization \cite[Chapter~III, \S2]{Macdonald} is
	\[
	P_{2\nu}(1,q,q^2,\ldots;q)
	=\frac{q^{2n(\nu)}}{\prod_{j\ge1}(q;q)_{N_j-N_{j+1}}},
	\qquad 2n(\nu)=\sum_{j\ge1}N_j(N_j-1).
	\]
	With $|\nu|=\sum_jN_j$, the sum in Theorem~\ref{thm:mod-endpoints} becomes
	\[
	\sum_{N_1\ge\cdots\ge N_k\ge0}
	\frac{z^{N_1+\cdots+N_k}
		q^{\sum_{j=1}^kN_j^2+(\sigma-1)\sum_{j=1}^kN_j}}
	{\prod_{j=1}^k(q;q)_{N_j-N_{j+1}}},\qquad N_{k+1}=0.
	\]
	 At $z=1$,  the choices $\sigma=1$ and $\sigma=2$ give $a=k$ and $a=0$ in \eqref{eq:intro-andrews}.  
	
	The endpoint sums belong to a broader connection between Hall--Littlewood functions and affine characters. Bartlett and Warnaar obtained expansions for families of integrable characters of types  $A_{2n}^{(2)}$, $C_n^{(1)}$ and $D_{n+1}^{(2)}$ \cite{BW}{. Griffin}, Ono and Warnaar evaluated some bounded Hall--Littlewood sums, including the ones we have  used in the proof of Corollary \ref{cor:intro-endpointproducts} \cite{GOW}.
	In \cite{WarnaarHL}, Warnaar related Hall--Littlewood identities to the $A_2$ Bailey method and Rogers--Ramanujan identities \cite{ASW}. 
	His later work connected the $A_2$ Rogers--Ramanujan identities with cylindric partitions \cite{WarnaarA2} and established the Kanade--Russell conjecture through an $A_2$ Bailey tree \cite{BaileyTree}. These $A_2^{(1)}$ character identities concern the untwisted affine extension of the root system of rank two $A_2$, whereas the $A$ family in this paper is the twisted algebra $A_{2n}^{(2)}$ \cite[Chapter~4]{Kac}.

	The paper is organized as follows. In  Section~\ref{sec:intervals}, we obtain the intervals from the original endpoint arrays and read them by the RSK algorithm. In  Section~\ref{sec:cylinder}, we draw the arrays as strips and separate intersecting paths on them without losing weights. In Section \ref{sec:envir},  we mainly consider cylinders composed of two copies of strips,  define the environments on it and discuss the loops. Section~\ref{sec:ext-section} states the required IMSS results  and  restricts those results to our cylinders with even environments on reflection axes. Finally, Section~\ref{sec:application} applies these results and completes the proofs of our main theorems.

\section{Arrays, interval chains and   RSK}
	\label{sec:intervals}
	
	The path inequalities in Section~\ref{sec:intro-section} involve every allowed
	starting position. We first determine which frequencies can remain
	nonzero under an endpoint boundary condition. 
	
	\subsection{Inclusion chains and their weights}
	
	Suppose first that $k>0$. We regard the row containing the unique nonzero boundary entry $k$  as the first row and number the rows by $s=1,\ldots,L$. Denote the unique nonzero boundary vertex   by $\beta=(1,i_0)$. Thus $s=r$ for
	$\mathbf k=(k,0^n)$, whereas $s=L+1-r$ for
	$\mathbf k=(0^n,k)$.  Put
	\[
	R=L-1,\qquad \sigma=i_0+2,\qquad i_0\in\{-1,0\}.
	\]
	In type $A$, the two endpoint boundaries give $i_0=0$ and $i_0=-1$,
	respectively. Both boundaries give $i_0=-1$ in type $C$ and $i_0=0$
	in type $D$. This explains the values of $\sigma$ in
	\eqref{eq:mod-parameters}. {The allowed vertices form}
	\[
	\Gamma=\{(s,i):1\le s\le R+1,\ i\ge-1,
	\ i-i_0\equiv s-1\pmod2\}.
	\]
	We continue to write $F(s,i)$ for the frequency at position $(s,i)$. The increasing and decreasing steps  of vertices are $(s,i)\to(s+1,i+1)$ and $(s,i)\to(s+1,i-1)$.
	
	Denote the set 
	\[
	\mathcal Z=\{(s,i)\in\Gamma:i>0,\ i\le i_0+s-1\}.
	\]
	For $(s,i)\in\Gamma$ in the same path as $\beta$, the rules of steps give $|i-i_0|\le s-1$. Then $\mathcal Z$ is the set of vertices
	on paths passing through $\beta$ and $(s,i)$. The paths have weights at least $k+F(s,i)$, so \eqref{eq:mod-admissible} gives $F(s,i)=0$ for such vertices.

	Let $\mathcal U=\{(s,i)\in\Gamma:i>0\}\setminus\mathcal Z${. This is}
	the region in which a positive frequency is still possible. Put
	\begin{equation}\label{eq:int-coordinates}
		A=\frac{i-\sigma-s+1}{2},\qquad B=A+s-1;
		\qquad s=B-A+1,\quad i=A+B+\sigma.
	\end{equation}
	The condition $i-i_0\equiv s-1\pmod2$ makes $A$ and $B$ integers. Moreover,
	\[
	i>i_0+s-1
	\quad\Longleftrightarrow\quad
	i\ge i_0+s+1=\sigma+s-1
	\quad\Longleftrightarrow\quad A\ge0.
	\]
	Thus \eqref{eq:int-coordinates} gives a bijection
	\begin{equation}\label{eq:int-domain}
		\mathcal U\longleftrightarrow
		\mathcal I_R:=\{[A,B]:A,B\in\Z,\ 0\le A\le B\le A+R\}.
	\end{equation}
	Here $[A,B]=\{A,A+1,\ldots,B\}$ is an integer interval, and its
	\emph{width} is $B-A$.  {Define the multiset $I$ by assigning each interval $[A,B]$ the multiplicity}
	\[
	m_I([A,B]):=F(B-A+1,A+B+\sigma).
	\]
	The support of a nonnegative function $f$ is the set of all $x$ satisfying $f(x)>0$. Denote the support of $m_I$ by $\{J\in\mathcal I_R:m_I(J)>0\}:=\supp(I)$. Its total
	multiplicity is $\#I=\sum_Jm_I(J)$. A \emph{chain} in $\supp(I)$ is a
	subset whose intervals are pairwise comparable by inclusion. 
	The empty set is also a chain. For example, the intervals $[1,2] \subset [1,3] \subset[0,4]$ form a chain, while $[1,3]$ and $[2,4]$ are incomparable.
	
	\begin{lemma}\label{lem:int-chainpath}
		Distinct vertices in $\mathcal U$ lie on a common path
		if and only if {their} intervals form an inclusion chain.  
	\end{lemma}
	\begin{proof}
		For two vertices $(s,i)$ and $(s',i')$ with $s<s'$, equation~\eqref{eq:int-coordinates}
		gives
		\begin{equation*}
			A'-A=\frac{i'-i-(s'-s)}{2},\qquad
			B'-B=\frac{i'-i+s'-s}{2}.
		\end{equation*}
		If a path joins the vertices, then $|i'-i|\le s'-s$, since every
		step changes $s$ by $1$ and $i$ by $1$ or $-1$. Thus $A'\le A$ and
		$B'\ge B$, which proves the forward implication.
		
		Conversely, the empty chain is realized by the path $(s,\sigma+s-1)$ for $ 1\leq s\leq {R+1}$. Order a nonempty chain as
		$[A_1,B_1]\subsetneq\cdots\subsetneq[A_m,B_m]$ for $m\leq R+1$, and let
		$(s_j,i_j)=(B_j-A_j+1,A_j+B_j+\sigma)$ be its vertices.
		Between consecutive vertices, take the steps
		\[
		\begin{aligned}
			\frac{s_{j+1}-s_j+i_{j+1}-i_j}{2}=B_{j+1}-B_j
		\quad\text{steps }(s,i)\longmapsto(s+1,i+1),\\
		\frac{s_{j+1}-s_j-(i_{j+1}-i_j)}{2}=A_j-A_{j+1}
		\quad\text{steps }(s,i)\longmapsto(s+1,i-1).
		\end{aligned}
		\]
		For a nonempty chain,  prepend $s_1-1$ steps of the form $(s,i)\mapsto(s+1,i+1)$, starting at $(1,2A_1+\sigma)$, and append $R+1-s_m$ steps of the same form. All intermediate values of $A$ remain nonnegative. This completes the path through the prescribed vertices to rows $1$ and $R+1$ in $\mathcal U$.
 	\end{proof}
	
	For an integer $h\ge1$, define
	\begin{equation}\label{eq:int-G}
		G_h(I)=\max_{\mathcal C_1,\ldots,\mathcal C_h}
		\sum_{J\in\mathcal C_1\cup\cdots\cup\mathcal C_h}m_I(J),
		\qquad G_0(I)=0,
	\end{equation}
	where each $\mathcal C_j$ is a chain in $\supp(I)$. The support is
	finite, so the maximum exists. The union is taken before the multiplicities
	are added. Thus visiting the same interval on two chains still
	collects its multiplicity only once.  
	The weight of a path is the sum of the frequencies at all its vertices. Consequently, for paths $P$ contained in $\mathcal U$,
	\begin{equation}\label{eq:int-pathmax}
		\max_P{\sum_{s=1}^{R+1}}F(s,i_s)=G_1(I).
	\end{equation}

	A path through $\beta$ has weight $k$ while every other path collects positive frequencies from an inclusion chain, so its weight is at most $G_1(I)$. Conversely, assign the multiplicities of $I$ to $\mathcal U$ via \eqref{eq:int-domain}, set the other frequencies to zero, and restore the prescribed boundary entries. It follows that admissible arrays correspond bijectively to
	finite multisets $I$ in $\mathcal I_R$ satisfying $G_1(I)\le k$.  {Each occurrence} of $[A,B]$ contributes one
	part of size $A+B+\sigma$ by \eqref{eq:int-coordinates}, so the corresponding coloured partition
	satisfies
	\begin{equation*}
		\ell(\lambda)=\#I,\qquad
		|\lambda|=\sum_{[A,B]\in\mathcal I_R}
		m_I([A,B])(A+B+\sigma).
	\end{equation*}

\begin{figure}[htbp]
		\centering
		\begin{adjustbox}{max width=\linewidth}%
		\begin{tikzpicture}[x=.82cm,y=.62cm,font=\footnotesize]
			\fill[black!6](-1.3,-.7)--(-.3,-.7)--(3.3,-4.3)--(-1.3,-4.3)--cycle;
			\foreach \s in {1,...,4}{\foreach \i in {-1,...,7}{
					\pgfmathtruncatemacro{\ok}{mod(\i+9+\s-1,2)}
					\ifnum\ok=0
					\ifnum\s<4
					\foreach \delta in {-1,1}{
						\pgfmathtruncatemacro{\j}{\i+\delta}
						\ifnum\j>-2 \ifnum\j<8
						\draw[black!22](\i,-\s)--(\j,{-\s-1});
						\fi\fi}
					\fi
					\fi}}
			\draw[thick,densely dotted,black!65](-1,-1)--(2,-4);
			\draw[very thick,petrol](1,-1)--(4,-4);
			\draw[very thick,brick,dashed](1,-1)--(2,-2)--(1,-3)--(2,-4);
			\foreach \s in {1,...,4}{
				\node[anchor=east]at(-1.55,-\s){$s=\s$};
				\foreach \i in {-1,...,7}{
					\pgfmathtruncatemacro{\ok}{mod(\i+9+\s-1,2)}
					\ifnum\ok=0\fill[black!45](\i,-\s)circle(1pt);\fi}}
			\foreach \x/\y/\f in {1/-1/1,2/-2/2,4/-4/1,5/-1/1}{
				\node[draw=petrol,fill=white,circle,inner sep=1.2pt]at(\x,\y){$\f$};}
			\node[draw=black,fill=white,rectangle,inner sep=1.8pt]at(-1,-1){$4$};
			\foreach \x/\y in {1/-3,2/-4}{
				\node[draw=black!45,fill=white,circle,inner sep=1.1pt]at(\x,\y){$0$};}
			\foreach \i in {-1,...,7}{\node at(\i,-.12){$\i$};}
			\node[anchor=east]at(-1.55,-.12){$i$};
			\draw[very thick,petrol](-.8,-5)--(.1,-5);
			\node[right]at(.15,-5){weight $4$};
			\draw[very thick,brick,dashed](3.1,-5)--(4,-5);
			\node[right]at(4.05,-5){weight $3$};
		\end{tikzpicture}%
		\end{adjustbox}
		\caption{Paths in the endpoint frequency array.}
		\label{fig:int-figarray}
	\end{figure}
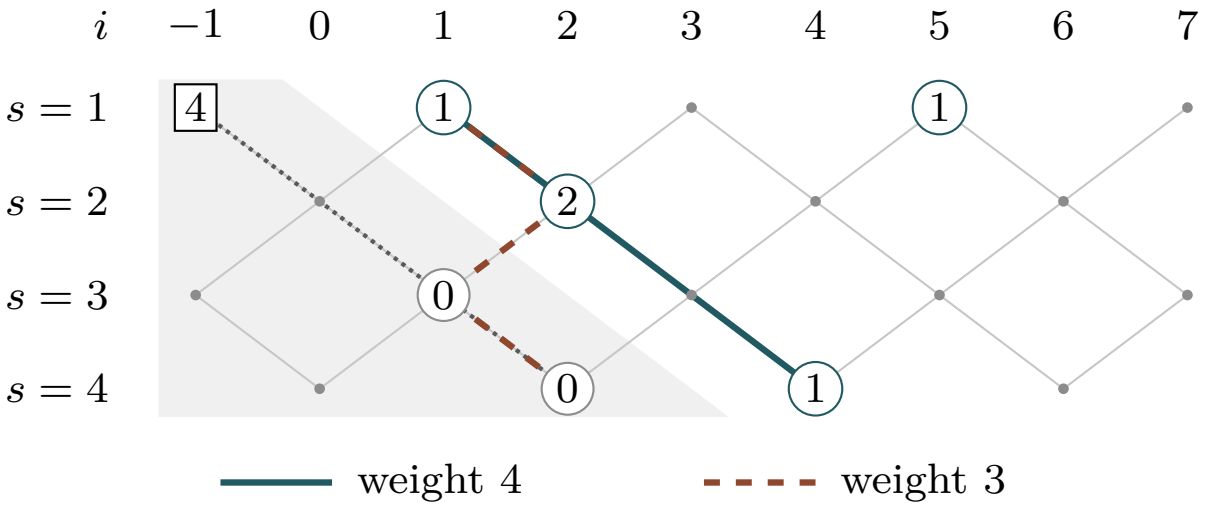

	\begin{example}\label{ex:int-example}
		Take type $A_4^{(2)}$ with boundary $(0,0,4)$, so $R=3$ and
		$\sigma=1$. Consider
		\begin{equation*}
			I=\{[0,0],[0,1],[0,1],[0,3],[2,2]\}.
		\end{equation*}
		The chain $[0,0]\subsetneq[0,1]\subsetneq[0,3]$ has total multiplicity
		$1+2+1=4$. A chain containing $[2,2]$ can additionally contain only
		$[0,3]$, so its {total multiplicity} is at most two. Hence $G_1(I)=4$.
		Two chains cover the support, giving $G_2(I)=5$ and
		$G_h(I)=5$ for every $h\ge2$. The corresponding coloured partition
		has length five and size $1+2+2+4+5=14$.
		
		 Figure~\ref{fig:int-figarray} shows one path in $A\ge0$, one entering $A<0$ and one passing through the unique nonzero boundary vertex.  The shaded region is $A<0$.
	\end{example}
	
	\subsection{\texorpdfstring{The ordinary RSK algorithm for an interval multiset}{The ordinary RSK algorithm for an interval multiset}}
	
	\leavevmode{To identify the partition whose partial row sums are $G_h(I)$, we apply the ordinary RSK algorithm} {\cite{Knuth}}. List all $M=\#I$ interval occurrences
	in the order
	\begin{equation}\label{eq:int-ordering}
		A_1\le\cdots\le A_M,
		\qquad A_j=A_{j+1}\Longrightarrow B_j\ge B_{j+1}.
	\end{equation}
	Each interval appears with its multiplicity.
	The corresponding two-line array is
	\begin{equation}\label{eq:int-biword}
		\begin{pmatrix}
			A_1&A_2&\cdots&A_M\\
			-B_1&-B_2&\cdots&-B_M
		\end{pmatrix}.
	\end{equation}
	Its columns are in nondecreasing lexicographic order, as required for
	ordinary RSK \cite[Section~3, Theorem~2]{Knuth}. {We row-insert $-B_j$ into the insertion tableau $P(I)$ and record $A_j$ in the  recording tableau $Q(I)$. Row insertion bumps the first strictly larger entry to the next row, or appends the inserted entry at the end if none exists.}
	The resulting tableaux have weakly increasing rows, strictly increasing
	columns, and a common shape
	\begin{equation*}
		\nu(I)=\operatorname{shape}P(I)=\operatorname{shape}Q(I).
	\end{equation*}
	
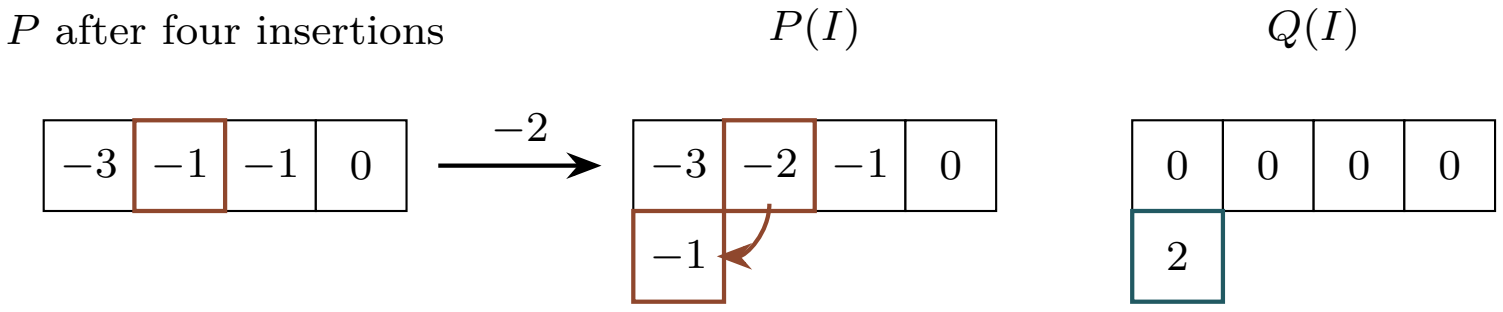
\begin{figure}[htbp]
		\centering
		\begin{adjustbox}{max width=\linewidth}%
		\begin{tikzpicture}[x=.6cm,y=.6cm,font=\footnotesize]
			\begin{scope}[shift={(0,0)}]
				\node at(2,1){$P$ after four insertions};
				\foreach \j/\a in {0/-3,1/-1,2/-1,3/0}{
					\draw[fill=white](\j,0)rectangle(\j+1,-1);
					\node at(\j+.5,-.5){$\a$};}
				\draw[brick,thick](1,0)rectangle(2,-1);
			\end{scope}
			\draw[->,thick](4.35,-.5)--(6.15,-.5)node[midway,above]{$-2$};
			\begin{scope}[shift={(6.5,0)}]
				\node at(2,1){$P(I)$};
				\foreach \j/\a in {0/-3,1/-2,2/-1,3/0}{
					\draw[fill=white](\j,0)rectangle(\j+1,-1);
					\node at(\j+.5,-.5){$\a$};}
				\draw[draw=brick,thick](0,-1)rectangle(1,-2);
				\node at(.5,-1.5){$-1$};
				\draw[brick,thick](1,0)rectangle(2,-1);
				\draw[->,brick,thick](1.5,-.92)to[out=-90,in=0](.92,-1.5);
			\end{scope}
			\begin{scope}[shift={(12,0)}]
				\node at(2,1){$Q(I)$};
				\foreach \j in {0,...,3}{
					\draw[fill=white](\j,0)rectangle(\j+1,-1);
					\node at(\j+.5,-.5){$0$};}
				\draw[draw=petrol,thick](0,-1)rectangle(1,-2);
				\node at(.5,-1.5){$2$};
			\end{scope}
		\end{tikzpicture}%
		\end{adjustbox}
		\caption{Ordinary row insertion for the interval multiset.}
		\label{fig:int-figrsk}
	\end{figure}

	For the multiset in Example~\ref{ex:int-example}, the ordered array is
	\[
	\begin{pmatrix}
		0&0&0&0&2\\
		-3&-1&-1&0&-2
	\end{pmatrix}.
	\]
	The first four insertions form the row $(-3,-1,-1,0)$.
	Inserting $-2$ replaces the first $-1$ and moves that entry into a new
	second row. The new cell of $Q$ receives the last top entry, namely
	$2$. The resulting tableaux are shown in Figure~\ref{fig:int-figrsk}.
	
	\begin{theorem}[Greene's theorem for words]\label{thm:int-greenetheorem}
		Let $w$ be a finite word over a totally ordered finite alphabet, and
		let its {shape under ordinary RSK row insertion} be $\eta$. For $h\ge1$, the
		maximum total length of $h$ weakly increasing subsequences with
		pairwise disjoint sets of positions is
		\[
		\eta_1+\cdots+\eta_h,
		\]
		where missing parts are zero and empty subsequences are allowed.
	\end{theorem}
	This is Greene's theorem \cite{Greene}{. The formulation} for words
	with repeated letters is stated explicitly in
	\cite[Theorem~5.1]{Sagan}.
	
	\begin{proposition}\label{prop:int-greene}
		For every finite multiset $I$ in $\mathcal I_R$ and every $h\ge0$,
		\begin{equation}\label{eq:int-greenesums}
			G_h(I)=\nu_1(I)+\cdots+\nu_h(I).
		\end{equation}
		In particular, $|\nu(I)|=\#I$, and an endpoint array is admissible if and only if $\nu_1(I)\le k$.
	\end{proposition}
	\begin{proof}
		Let $w=(-B_1,\ldots,-B_M)$ be the bottom word of
		\eqref{eq:int-biword}. If positions $j_1<\cdots<j_p$ form a weakly
		increasing subsequence of $w$, then
		\[
		A_{j_1}\le\cdots\le A_{j_p},\qquad
		B_{j_1}\ge\cdots\ge B_{j_p}.
		\]
		Their intervals therefore form a chain, in weakly decreasing order of
		inclusion. Intervals given by repeated occurrences are regarded as distinct.
		For $h$ disjoint weakly increasing subsequences, take the
		chain of distinct intervals selected by each. The subsequences' total length is
		at most the sum of the multiplicities over the union of those
		chains, and hence at most $G_h(I)$.
		
		Conversely, choose chains $\mathcal C_1,\ldots,\mathcal C_h$
		attaining $G_h(I)$. For each interval in their union, choose one of
		the chains containing it and assign all its occurrences to that
		chain. {The sets of assigned word positions are pairwise disjoint. Reading these sets in the original word order gives $h$ weakly increasing subsequences. Their total length is exactly $G_h(I)$.}
		
		Thus $G_h(I)$ equals the subsequence maximum in
		Theorem~\ref{thm:int-greenetheorem}. Applying that theorem proves
		\eqref{eq:int-greenesums}. Row insertion adds one cell for each of the
		$M$ letters, so $|\nu(I)|=M$. The admissibility criterion follows
		from \eqref{eq:int-pathmax} and the case $h=1$.
		For $h=0$, both sides of \eqref{eq:int-greenesums} are zero by definition.
	\end{proof}

\section{Paths and loops}\label{sec:cylinder}
	
\begin{figure}[H]
		\centering
		\begin{minipage}[t]{.35\linewidth}
			\vspace{0pt}
			\centering
			\begin{adjustbox}{max width=\linewidth}%
			\begin{tikzpicture}[x=.78cm,y=.37cm,font=\footnotesize]
				\fill[black!2](1,.5)rectangle(4,8.6);
				\foreach \s in {1,2,3}{\foreach \i in {1,...,8}{
						\pgfmathtruncatemacro{\ok}{mod(\s+\i,2)}
						\ifnum\ok=0
						\ifnum\i<8\draw[black!14](\s,\i)--(\s+1,\i+1);\fi
						\ifnum\i>1\draw[black!14](\s,\i)--(\s+1,\i-1);\fi
						\fi}}
				\foreach \s in {1,4}{\draw[densely dashed,black!45](\s,.5)--(\s,8.6);}
				\draw[very thick,petrol](1,1)--(4,4);
				\draw[very thick,brick](1,5)--(4,8);
				\foreach \p/\f in {(1,1)/1,(2,2)/2,(4,4)/1,(1,5)/1}{
					\node[circle,draw,fill=white,inner sep=.6pt]at\p{$\f$};}
				\foreach \s in {1,...,4}{\node[below]at(\s,.3){$\s$};}
				\foreach \i in {1,4,5,8}{\node[left]at(.85,\i){$\i$};}
				\node[left]at(.85,9){$i$};\node[right]at(4.12,.25){$s$};
				\node[font=\footnotesize]at(2.5,9.55){(a) Two strip paths};
			\end{tikzpicture}%
			\end{adjustbox}
		\end{minipage}\hfill
		\begin{minipage}[t]{.61\linewidth}
			\vspace{0pt}
			\centering
			\begin{adjustbox}{max width=\linewidth}%
			\begin{tikzpicture}[x=.83cm,y=.37cm,font=\footnotesize]
				\fill[petrol!5] (0,.5) rectangle (3,8.6);
				\fill[brick!6] (3,.5) rectangle (6,8.6);
				
				\foreach \j in {0,...,5}{
					\foreach \i in {1,...,8}{
						\pgfmathtruncatemacro{\ok}{mod(\j+\i-1,2)}
						\ifnum\ok=0
						\ifnum\i<8
						\draw[black!14]
						(\j,\i)--(\j+1,\i+1);
						\fi
						\ifnum\i>1
						\draw[black!14]
						(\j,\i)--(\j+1,\i-1);
						\fi
						\fi
					}
				}
				
				\foreach \j in {0,3,6}{
					\draw[densely dashed,black!45]
					(\j,.5)--(\j,8.6);
				}
				
				\draw[very thick,petrol]
				(0,1)--(3,4);
				\draw[very thick,petrol,dashed]
				(3,4)--(6,1);
				\draw[very thick,brick]
				(0,5)--(3,8);
				\draw[very thick,brick,dashed]
				(3,8)--(6,5);
				
				\foreach \p in {
					(0,1),(1,2),(3,4),(5,2),
					(6,1),(0,5),(6,5)
				}{
					\node[circle,draw,fill=white,inner sep=.6pt]
					at \p {$2$};
				}
				
				\foreach \j/\lab in {
					0/1,1/2,2/3,3/4,4/5,5/6,6/7
				}{
					\node[below] at (\j,.3) {$\lab$};
				}
				
				\foreach \i in {1,4,5,8}{
					\node[left] at (-.12,\i) {$\i$};
				}
				\node[left] at (-.12,9) {$i$};
				\node[right] at (6.15,.25) {$s'$};
				
				\node[font=\footnotesize] at (3,9.55)
				{(b) The two copies joined};
				\node at (3,-1.35)
				{Identify equal heights at the two boundaries.};
			\end{tikzpicture}%
			\end{adjustbox}
		\end{minipage}
		\caption{The strip and its reflected copy.}
		\label{fig:cyl-overview}
	\end{figure}
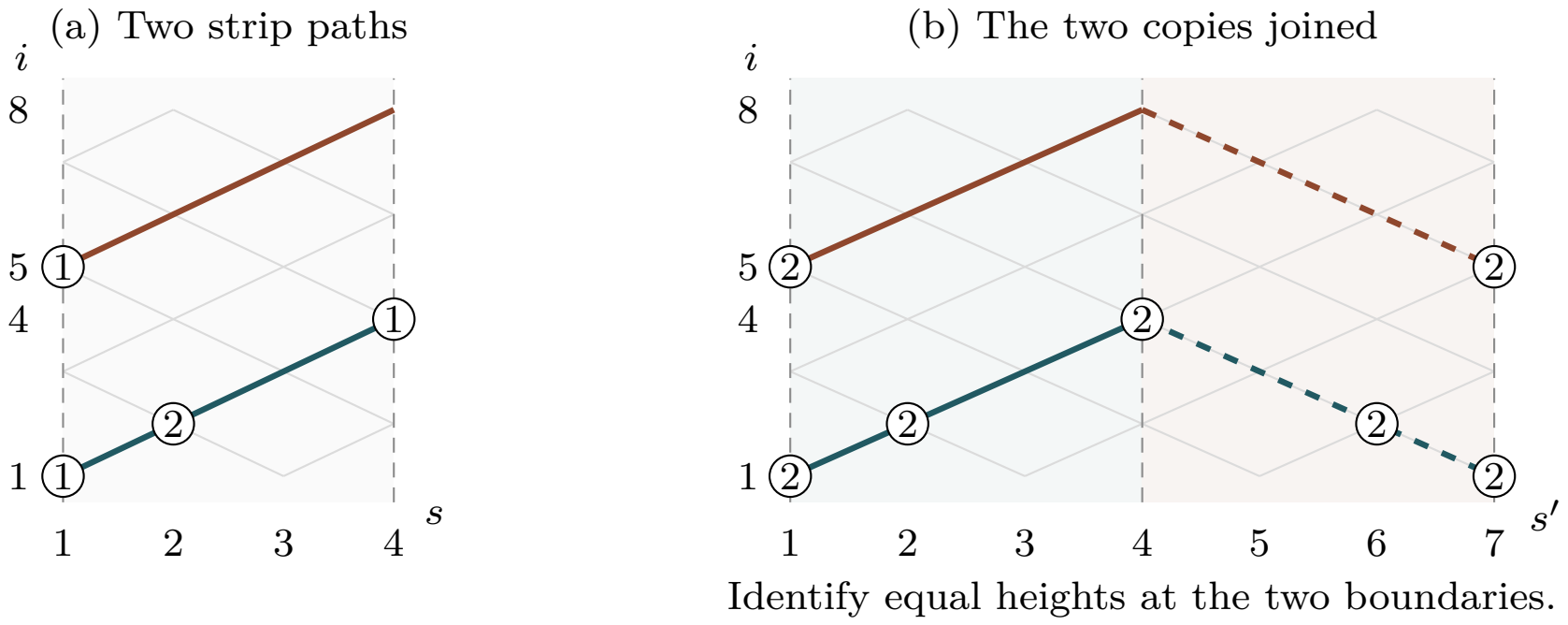

	Given an array, we can draw it as a strip by rotating it $90$ degrees counterclockwise for 	$\mathbf k=(k,0^n)$  and setting the boundary weights to zero. When $\mathbf k=(0^n,k)$, we first reverse the rows and then rotate.
	The original row number $s$ runs
	horizontally and the vertical coordinate
	is still the part size $i$. We next take a second copy of the strip,
	reverse its row order, and {join the copies at equal heights along their boundary rows, giving a cylinder}. A path and its
	reflected copy then form a  loop around the cylinder. Figure~\ref{fig:cyl-overview} shows this construction. Take $R=3$ and $\sigma=1$. The two paths shown here for the multiset of Example~\ref{ex:int-example} collect weights $4$ and $1$.
	Their two copies occupy $1\le s'\le4$ and $4\le s'\le7$, with equal
	heights at $s'=1$ and $s'=7$ identified. The resulting loops have weights
	$8$ and $2$, twice the weights of the corresponding paths.

	To construct vertex-disjoint loops in an aforementioned cylinder, we first separate the paths at their common vertices while retaining every vertex. 	
	Fix $R\ge1$ and $\sigma\in\{1,2\}$, and let $I$ be a finite multiset
	of intervals in $\mathcal I_R$. We use the strip 
	\begin{equation}\label{eq:cyl-strip}
		\mathcal S_R=\{(s,i)\in\mathbb Z^2:1\le s\le R+1,\ i-\sigma\equiv s-1\pmod2\}.
	\end{equation}
	Its directed edges are $(s,i)\longrightarrow(s+1,i\pm1)$. A
	\emph{crossing path} in $\mathcal S_R$ starts in row $1$ and ends in row $R+1$. It is determined by a sequence $(i_{1},\ldots,i_{R+1})$ with
	$i_{s}-\sigma\equiv s-1\pmod2$ and $|i_{s+1}-i_{s}|=1$.
	A path in the frequency array then becomes a crossing path in $\mathcal S_R$.
	We also let
	\[
	\mathcal S_R^+=\{(s,i)\in\mathcal S_R:i\ge\sigma+s-1\}.
	\]
	By \eqref{eq:int-coordinates}, its vertices correspond to intervals with
	$A\geq 0$. For $ (s,i) \in \mathcal S_R$, define the vertex weight by 
	\begin{equation*}
		w(s,i)=
		\begin{cases}
			m_I([A,A+s-1]),&A=(i-\sigma-s+1)/2\ge0,\\
			0,&A<0.
		\end{cases}
	\end{equation*}
	The weights are zero outside $\mathcal S_R^+$. For a path $P$, let $V(P)$ be its vertex set and let its weight be $\sum_{u\in V(P)}w(u)$. For a path family
	$\mathcal P=(P_1,\ldots,P_h)$, its union weight is
	\[
	\operatorname{wt}_w(\mathcal P)
	=\sum_{(s,i)\in V(P_1)\cup\cdots\cup V(P_h)}w(s,i).
	\]
	A common vertex contributes once, even when several paths pass through it.
	When the paths are vertex-disjoint, this is also the sum of their individual {weights}. This convention agrees with the weighted union of chains in
	\eqref{eq:int-G}.
	
	\begin{lemma}\label{lem:cyl-separation}
		For  $h\ge1$,
		there {exist} $h$ vertex-disjoint
		crossing paths contained in $\mathcal S_R^+$ {with union weight $G_h(I)$, the maximum over all $h$ crossing paths in $\mathcal S_R$}.
	\end{lemma}
	
	\begin{proof}
		The supported vertices on a crossing path form an inclusion chain by \eqref{eq:int-coordinates}, so any $h$ paths have union weight at most $G_h(I)$. Choose $h$ interval chains attaining \eqref{eq:int-G} and realize them on paths in $\mathcal S_R^+$ by Lemma~\ref{lem:int-chainpath}. Their union weight is therefore exactly $G_h(I)$. Write their heights in column  $s$ in weakly increasing order:
		\[
		x_1(s)\le x_2(s)\le\cdots\le x_h(s).
		\]
		
		Since the directed edges in $\mathcal S_R$ are $(s,i)\longrightarrow(s+1,i\pm1)$, we have
		\begin{equation}\label{eq:cyl-sortedstep}
			|x_a(s+1)-x_a(s)|\le1.
		\end{equation}
		To separate the equal heights, define
		\begin{equation}\label{eq:cyl-separatingmap}
			y_a(s)=\max_{1\le r\le a}\{x_r(s)+2(a-r)\},
			\qquad 1\le a\le h.
		\end{equation}
		For a fixed $a$, we have $|y_a(s+1)-y_a(s)|\le1$ by  \eqref{eq:cyl-sortedstep}. Also, \eqref{eq:cyl-strip} forces  $y_a(s) \equiv \sigma+s-1  \pmod 2$. Thus $|y_a(s+1)-y_a(s)|=1$. Moreover,
		\begin{equation}\label{eq:cyl-separatingrecursion}
			y_1(s)=x_1(s),\qquad
			y_{a+1}(s)=\max\{x_{a+1}(s),y_a(s)+2\}.
		\end{equation}
		The new paths with heights $y_{a}(s)$ are therefore vertex-disjoint. Since
		$y_a(s)\ge x_a(s)\ge\sigma+s-1$, they remain in
		$\mathcal S_R^+$.
		
		We now check that the operation retains every previously visited vertex.
		Fix $s$ and {any index $a$}, and suppress $s$ in the notation. Let $b\le a$
		be the largest index with $y_b=x_b$. {Such an index exists} because
		$y_1=x_1$. {For $b<r\le a$, maximality gives $y_r>x_r$, so \eqref{eq:cyl-separatingrecursion} forces $y_r=y_{r-1}+2$.} Thus $y_b,\ldots,y_a$ {form an arithmetic progression with common difference $2$, and} 
		$y_{b}=x_b\le x_a\le y_a$. Equation~\eqref{eq:cyl-separatingmap} shows these heights have
		the same parity. Hence, there exists an index $i$ with $b\leq i\leq a$ such that $y_{i}=x_{a}$.
		%
		Every height $x_a$ visited by the old paths is therefore visited by a new path in the same row.
		
		All {vertex weights} are nonnegative, so the new union weight is at least the old
		weight $G_h(I)$. Together with the upper bound proved above, equality follows. 
	\end{proof}
	
	\begin{example}\label{ex:cyl-intersectionexample}
		Take $R=4$, $\sigma=1$, and the three crossing paths
		\[
		(1,2,3,4,5),\qquad (5,4,3,4,5),\qquad (3,4,5,6,5).
		\]
		They lie in $\mathcal S_4^+$ and have several common vertices.
		The intersecting  and  separated  paths are shown in Figure~\ref{fig:cyl-separationfigure}.
		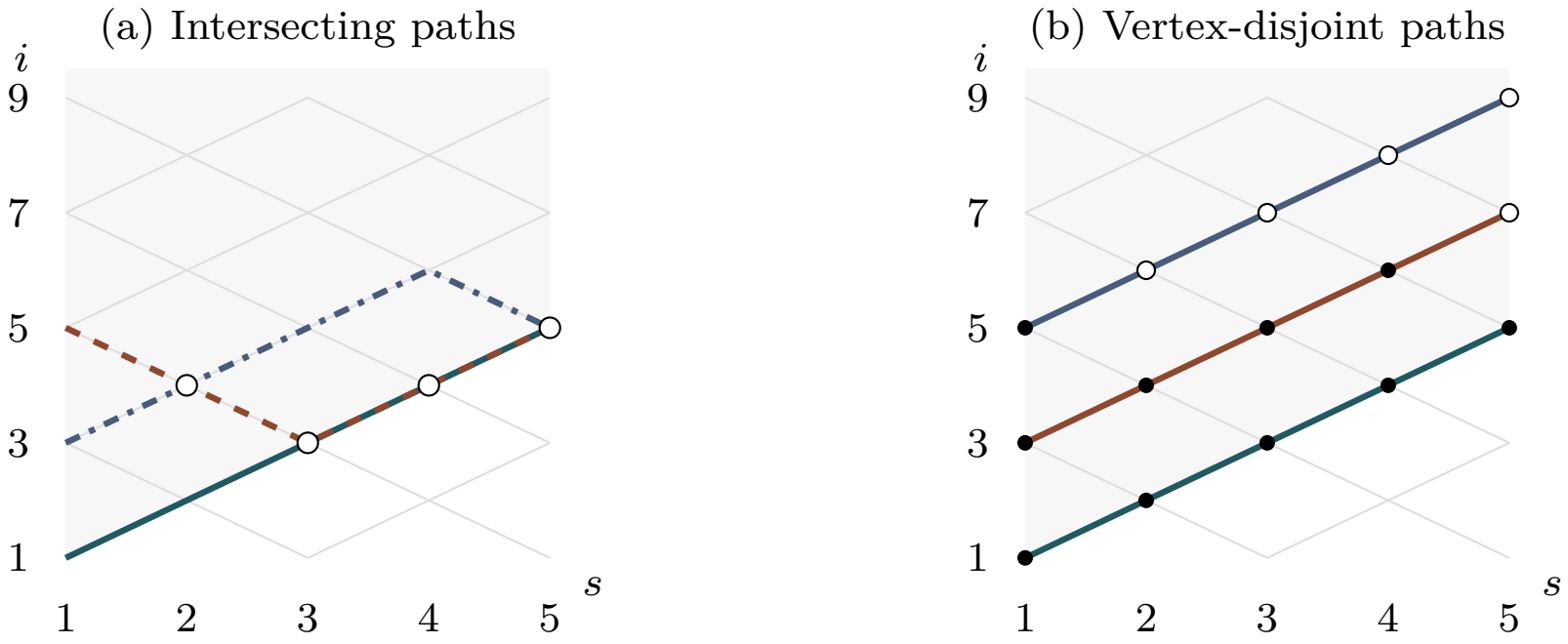
\begin{figure}[htbp]
			\centering
			\begin{minipage}[t]{.48\linewidth}
				\centering
				\begin{adjustbox}{max width=\linewidth}%
				\begin{tikzpicture}[x=.82cm,y=.39cm,font=\footnotesize]
					\fill[black!3](1,1)--(5,5)--(5,9.5)--(1,9.5)--cycle;
					\foreach \s in {1,...,4}{\foreach \i in {1,...,9}{
							\pgfmathtruncatemacro{\ok}{mod(\s+\i,2)}
							\ifnum\ok=0
							\ifnum\i<9\draw[black!13](\s,\i)--(\s+1,\i+1);\fi
							\ifnum\i>1\draw[black!13](\s,\i)--(\s+1,\i-1);\fi
							\fi}}
					\draw[very thick,petrol](1,1)--(2,2)--(3,3)--(4,4)--(5,5);
					\draw[very thick,brick,dashed](1,5)--(2,4)--(3,3)--(4,4)--(5,5);
					\draw[very thick,slate,dash dot](1,3)--(2,4)--(3,5)--(4,6)--(5,5);
					\foreach \p in {(2,4),(3,3),(4,4),(5,5)}{
						\node[circle,draw=black,fill=white,inner sep=1.4pt]at\p{};}
					\foreach \s in {1,...,5}{\node[below]at(\s,.5){$\s$};}
					\foreach \i in {1,3,5,7,9}{\node[left]at(.85,\i){$\i$};}
					\node[left]at(.85,9.7){$i$};\node[right]at(5.12,.5){$s$};
					\node[font=\footnotesize]at(3,10.2){(a) Intersecting paths};
				\end{tikzpicture}%
				\end{adjustbox}
			\end{minipage}\hfill
			\begin{minipage}[t]{.48\linewidth}
				\centering
				\begin{adjustbox}{max width=\linewidth}%
				\begin{tikzpicture}[x=.82cm,y=.39cm,font=\footnotesize]
					\fill[black!3](1,1)--(5,5)--(5,9.5)--(1,9.5)--cycle;
					\foreach \s in {1,...,4}{\foreach \i in {1,...,9}{
							\pgfmathtruncatemacro{\ok}{mod(\s+\i,2)}
							\ifnum\ok=0
							\ifnum\i<9\draw[black!13](\s,\i)--(\s+1,\i+1);\fi
							\ifnum\i>1\draw[black!13](\s,\i)--(\s+1,\i-1);\fi
							\fi}}
					\draw[very thick,petrol](1,1)--(5,5);
					\draw[very thick,brick](1,3)--(5,7);
					\draw[very thick,slate](1,5)--(5,9);
					\foreach \p in {(1,1),(1,3),(1,5),(2,2),(2,4),(3,3),(3,5),(4,4),(4,6),(5,5)}{
						\fill\p circle(1.5pt);}
					\foreach \p in {(2,6),(3,7),(4,8),(5,7),(5,9)}{
						\node[circle,draw,fill=white,inner sep=1.2pt]at\p{};}
					\foreach \s in {1,...,5}{\node[below]at(\s,.5){$\s$};}
					\foreach \i in {1,3,5,7,9}{\node[left]at(.85,\i){$\i$};}
					\node[left]at(.85,9.7){$i$};\node[right]at(5.12,.5){$s$};
					\node[font=\footnotesize]at(3,10.2){(b) Vertex-disjoint paths};
				\end{tikzpicture}%
				\end{adjustbox}
			\end{minipage}
			\caption{Separating three intersecting paths.}
			\label{fig:cyl-separationfigure}
		\end{figure}
		%
	\end{example}

\section{Environments on  cylinders}\label{sec:envir}

	\leavevmode{To connect the doubled strip with IMSS's results, we use the Cartesian square lattice $\mathbb Z^2$, with horizontal and vertical unit edges, and the half-integer lattice $(\mathbb Z+\tfrac12)^2$. Environment weights are placed at the vertices of the half-integer lattice, which are the centres of the unit squares, as in \cite[(1.11)  and Figure~6]{IMSS}.}
	
		\subsection{The strips on the cylinder}
	Identifying planar vertices that differ by an integer multiple of $(R,-R)$ gives the two cylinders \cite[Section~1.4]{IMSS}:
	\begin{equation*}
		C_R=\mathbb Z^2/\mathbb Z(R,-R),\qquad C'_R=(\mathbb Z+\tfrac12)^2/\mathbb Z(R,-R).
	\end{equation*}
	For a point $(x,y)$ of either lattice, we write $[x,y]$ for its class in the corresponding quotient. Thus $(x,y)$ is a planar representative and $[x,y]$ is a cylinder vertex, with
	\[
	[x,y]=[x+mR,y-mR]\qquad(m\in\mathbb Z).
	\]
	An \emph{environment} is a nonnegative integer weight function
	$c:C'_R\to\mathbb Z_{\ge0}$ with finite support on this quotient. {Its value $c(u)$ is the environment weight at the vertex $u\in C'_R$.}
	
\begin{figure}[htbp]
  \centering
  \begin{minipage}[t]{.47\linewidth}
    \vspace{0pt}\centering
    \begin{adjustbox}{max width=\linewidth}%
    \begin{tikzpicture}[x=.82cm,y=.62cm,font=\footnotesize,>=Stealth]
      \node at (3,5.95) {(a) Unrolled strip};
      \begin{scope}
        \clip (-.04,-.04) rectangle (6.04,5.04);
        \fill[petrol!7] (0,0) rectangle (3,5);
        \fill[brick!8] (3,0) rectangle (6,5);
        \fill[petrol!14] (2,2)--(3,3)--(2,4)--(1,3)--cycle;
        \foreach \j in {0,...,5}{\foreach \i in {0,...,5}{
          \pgfmathtruncatemacro{\p}{mod(\j+\i,2)}
          \ifnum\p=0
            \draw[black!24] (\j,\i)--(\j+1,\i+1);
            \draw[black!24] (\j,\i)--(\j+1,\i-1);
          \else
            \draw[brick!28,densely dotted] (\j,\i)--(\j+1,\i+1);
            \draw[brick!28,densely dotted] (\j,\i)--(\j+1,\i-1);
          \fi
        }}
        \foreach \j in {0,3,6}{\draw[black!45,densely dashed] (\j,0)--(\j,5);}
        \foreach \j in {0,...,6}{\foreach \i in {0,...,5}{
          \pgfmathtruncatemacro{\p}{mod(\j+\i,2)}
          \ifnum\p=0 \fill[black!80] (\j,\i) circle (1pt);
          \else \fill[brick] (\j,\i) circle (1.4pt);\fi
        }}
        \draw[black!65,thick] (2,2)--(3,3)--(2,4)--(1,3)--cycle;
        \draw[petrol,very thick] (0,1)--(3,4)--(6,1);
        \draw[petrol,very thick,->] (1.05,2.05)--(1.55,2.55);
        \draw[petrol,very thick,->] (4.05,2.95)--(4.55,2.45);
      \end{scope}
      \foreach \j in {0,...,6}{\node[below] at (\j,-.14) {$\j$};}
      \foreach \i in {0,...,5}{\node[left] at (-.13,\i) {$\i$};}
      \node[right] at (6.20,-.14) {$j$};
      \node[above] at (-.13,5.18) {$i$};
      \foreach \p in {(0,1),(3,4),(6,1)}{\fill[petrol] \p circle (2pt);}
      \node[above right,fill=white,inner sep=1pt] at (.04,1.04) {$S$};
      \node[above right,fill=white,inner sep=1pt] at (3.04,4.04) {$M$};
      \node[above left,fill=white,inner sep=1pt] at (5.96,1.04) {$E$};
      \fill[brick] (2,3) circle (2pt);
      \node[above left,fill=white,inner sep=1pt] at (1.95,3.03) {$0$};
      \node at (3,-1.18) {$S=(0,1),\quad M=(3,4),\quad E=(6,1)$};
    \end{tikzpicture}%
    \end{adjustbox}
  \end{minipage}\hfill
  \begin{minipage}[t]{.51\linewidth}
    \vspace{0pt}\centering
    \begin{adjustbox}{max width=\linewidth}%
    \begin{tikzpicture}[x=.68cm,y=.68cm,font=\footnotesize,>=Stealth]
      \node at (.5,3.95) {(b) Cartesian representatives};
      \begin{scope}
        \clip (-2,-2) rectangle (3,3);
        \fill[petrol!7] (-10,-10)--(10,10)--(10,13)--(-10,-7)--cycle;
        \fill[brick!8] (-10,-10)--(10,10)--(10,7)--(-10,-13)--cycle;
        \fill[petrol!14] (-1,0) rectangle (0,1);
        \draw[step=1,black!22] (-2,-2) grid (3,3);
        \foreach \x in {-2,...,3}{\foreach \y in {-2,...,3}{
          \fill[black!80] (\x,\y) circle (1pt);
        }}
        \foreach \x in {-1.5,-.5,...,2.5}{\foreach \y in {-1.5,-.5,...,2.5}{
          \fill[brick] (\x,\y) circle (1.4pt);
        }}
        \foreach \d in {-3,0,3}{\draw[black!50,densely dashed] (-8,{-8-\d})--(8,{8-\d});}
        \draw[black!65,thick] (-1,0) rectangle (0,1);
        \draw[black!55,densely dashed,->] (-.5,2.5)--(2.5,-.5);
        \draw[petrol,very thick] (-.5,2.5)--(-.5,-.5)--(2.5,-.5);
        \draw[petrol,very thick,->] (-.5,1.95)--(-.5,1.35);
        \draw[petrol,very thick,->] (.75,-.5)--(1.35,-.5);
      \end{scope}
      \draw[->,black!60] (-2.2,0)--(3.4,0) node[right] {$x$};
      \draw[->,black!60] (0,-2.2)--(0,3.4) node[left] {$y$};
      \foreach \x in {-2,-1,1,2,3}{\node[above,fill=white,inner sep=.7pt] at (\x,.06) {$\x$};}
      \foreach \y in {-2,-1,1,2,3}{\node[right,fill=white,inner sep=.7pt] at (.05,\y) {$\y$};}
      \node[below right,fill=white,inner sep=.7pt] at (.04,-.02) {$0$};
      \node[rotate=45,fill=white,inner sep=1pt] at (-2.17,1.05) {$x-y=-3$};
      \node[rotate=45,fill=white,inner sep=1pt] at (2.05,2.23) {$x=y$};
      \node[rotate=45,fill=white,inner sep=1pt] at (1.03,-2.23) {$x-y=3$};
      \foreach \p in {(-.5,2.5),(-.5,-.5),(2.5,-.5)}{\fill[petrol] \p circle (2pt);}
      \node[above left,fill=white,inner sep=1pt] at (-.55,2.55) {$S$};
      \node[below left,fill=white,inner sep=1pt] at (-.55,-.55) {$M$};
      \node[below right,fill=white,inner sep=1pt] at (2.55,-.55) {$E$};
      \fill[brick] (-.5,.5) circle (2pt);
      \node[left,fill=white,inner sep=1pt] at (-.70,.5) {$0$};
      \node at (.5,-3.18) {$c([-\tfrac12,\tfrac12])=0,\qquad E=S+(3,-3)$};
    \end{tikzpicture}%
    \end{adjustbox}
  \end{minipage}
  \caption{The strip and Cartesian coordinates.}
  \label{fig:cyl-latticefigure}
\end{figure}
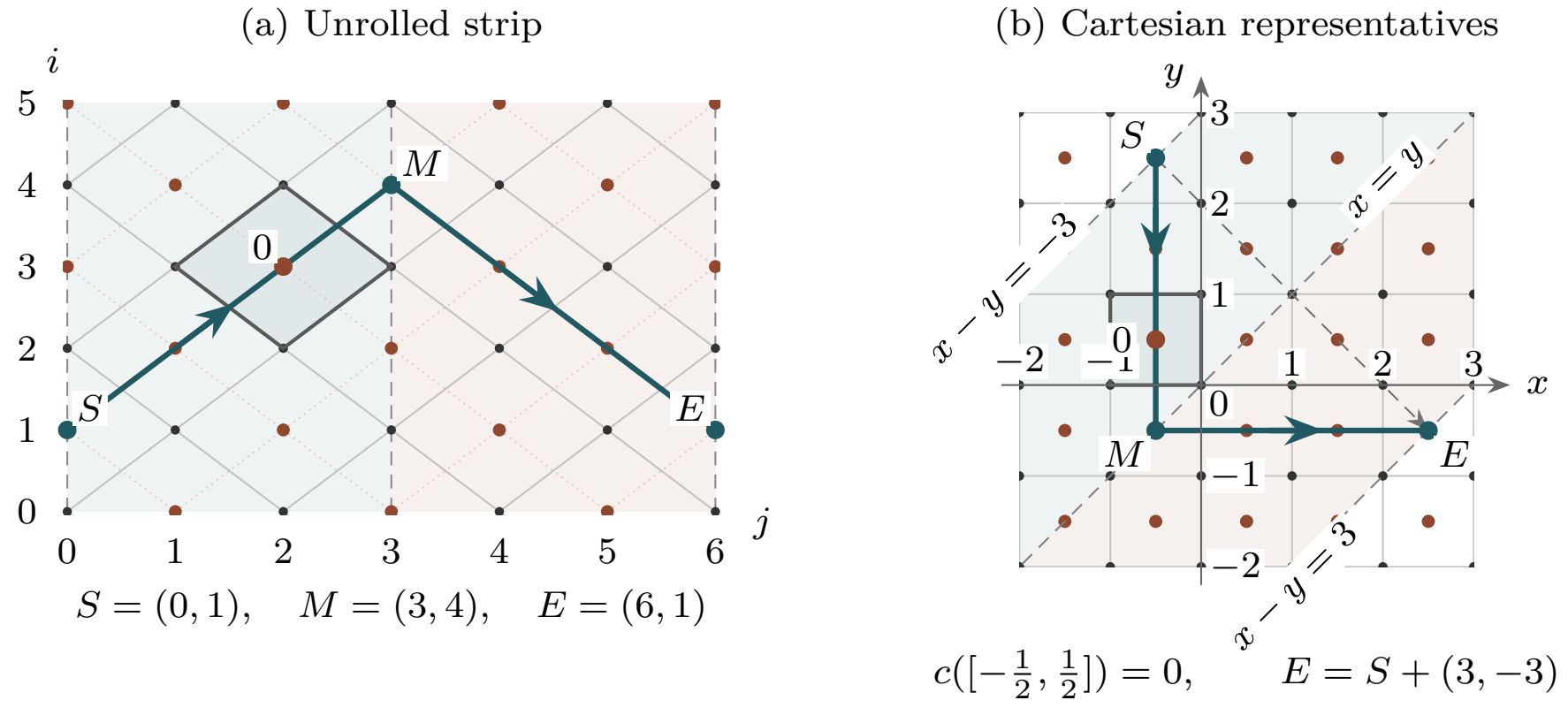

	To relate these Cartesian coordinates to the two joined strips, we use the coordinate  transformation
	\begin{equation}\label{eq:mod-cylcoords}
		j=x-y-R\pmod{2R},\qquad
		i=R+\sigma-1-x-y.
	\end{equation}
	The cyclic position $j$ and height $i$ are unchanged when $(x,y)$ is translated by $(R,-R)$. In the figures we choose representatives in the diagonal strip $-R\le x-y\le R$, so that $j=x-y+R$ ranges from $0$ to $2R$. This agrees with \eqref{eq:mod-cylcoords} modulo $2R$, and the inverse relation for these representatives is
	\[
	(x,y)=\left(\frac{\sigma-1-i+j}{2},\frac{2R+\sigma-1-i-j}{2}\right).
	\]
	The condition $i-\sigma\equiv j\pmod2$ makes both coordinates half-integers. Replacing $j$ by $j+2R$ adds $(R,-R)$, so the inverse determines a unique vertex of $C'_R$. We then rewrite the strip $\mathcal S_R$  with coordinates $s$ and $i$ as  follows:
	the first copy  has coordinate $j=s-1$, for $0\le j\le R$ and the
	second  has coordinate $j=2R-s+1$, for $R\le j\le2R$. In both copies
	$i-\sigma\equiv j\pmod2$.
	With this choice of representative, the first strip lies between boundaries $x-y=-R$ and $x=y$, and the reflected strip lies between $x=y$ and $x-y=R$. The two boundaries $x-y=\pm R$ are identified by $(R,-R)$. Figure~\ref{fig:cyl-latticefigure} shows these strips for $R=3$ and $\sigma=1$. The loop of weight $8$ in Figure~\ref{fig:cyl-overview}(b) is represented by the path from $S=(-\tfrac12,\tfrac52)$ through $M=(-\tfrac12,-\tfrac12)$ to $E=(\tfrac52,-\tfrac12)$. Since $E-S=(3,-3)$, its endpoints are identified on the cylinder.

		Transposition gives an involution {on $C'_R$}
	\[
	\tau[x,y]=[y,x].
	\]		 Its fixed vertices satisfy $x-y\in R\mathbb Z$. Equation~\eqref{eq:mod-cylcoords} sends $\tau$ to $(j,i)\mapsto(-j,i)$, so these are precisely the two joining lines $j=0$ and $j=R$, which we call the \emph{seams}. See Figure \ref{fig:cyl-latticefigure} for an example.	
	An environment $c:C'_R\to\mathbb Z_{\ge0}$ is called
	\emph{symmetric} if
	\[
	c(\tau u)=c(u)\qquad(u\in C'_R).
	\]
	
	For an interval $J=[A,B]\in\mathcal I_R$, put
	\begin{equation}\label{eq:mod-foldmap}
		\begin{split}
			p(J)&=[-A-\tfrac12,R-B-\tfrac12],\\
			c_I(u)&=\sum_{J\in\mathcal I_R}m_I(J)
			\bigl(\mathbf1_{\{u=p(J)\}}+\mathbf1_{\{u=\tau p(J)\}}\bigr).
		\end{split}
	\end{equation}
	We call $I\mapsto c_I$ the \emph{folding map} and $c_I$ the \emph{folded environment} of $I$. Only finitely many terms are nonzero. By \eqref{eq:mod-cylcoords},  $p(J)$ has coordinates
	$j=B-A=s-1$ and $i=A+B+\sigma$.
	The definition of $c_I$ places the same weight at the reflected vertex $\tau p(J)$, as in
	the picture in Figure~\ref{fig:cyl-overview}.
	When $j$ is $0$ or $R$, the vertex and its reflection 
	coincide, and the two contributions give weight $2m_I(J)$ at the seam.
	
	We next describe exactly which environments occur. Every vertex {of $C'_R$} has unique
	  coordinates with layer $\ell$,
	\begin{equation}\label{eq:mod-layers}
		u_{ab\ell}=[a-\tfrac12,b-\tfrac12-(\ell+1)R],
		\qquad 1\le a,b\le R,\quad\ell\in\mathbb Z.
	\end{equation}
	Indeed, translation by a multiple of the period $(R,-R)$ first places the first coordinate in
	$(0,R)$, and the second coordinate then determines its residue $b-1/2$
	and its layer index $\ell$. Write $c_{ab\ell}=c(u_{ab\ell})$.
	Here $a,b\in\{1,\ldots,R\}$ are residue indices, with planar representative $(x,y)=(a-\tfrac12,b-\tfrac12-(\ell+1)R)$.
	In layer coordinates, {the symmetry of an environment $c$ is equivalent to}
	\[
	c_{ab\ell}=c_{ba\ell}
	\qquad(1\le a,b\le R,\ \ell\in\mathbb Z).
	\]
	
	Transposition $\tau$ interchanges $a$ and $b${: adding $(\ell+1)(R,-R)$ to the transposed representative $(y,x)$ gives a representative of $u_{ba\ell}$}.
	In the {coordinates of the doubled strip}, these vertices satisfy
	\begin{equation}\label{eq:cyl-layerprojection}
		j\equiv a-b+R\ell\pmod{2R},\qquad
		i=(\ell+2)R+\sigma-a-b.
	\end{equation}
	The representatives in \eqref{eq:mod-layers} lie in the square $0<x<R$, $-(\ell+1)R<y<-\ell R$.
	
	The negative half-cylinder of \cite[Section~1.7]{IMSS} is
	\begin{equation*}
		C_R^{\prime-}
		=\{[x,y]:(x,y)\in(\mathbb Z+\tfrac12)^2,\ x<0,
		\ 0<y<R\}.
	\end{equation*}
	The vertices
	$[a-\tfrac12-(\ell+1)R,b-\tfrac12]$ lie in $C_R^{\prime-}$ exactly
	when $\ell\ge0$. 
	
\begin{figure}[htbp]
  \centering
  \begin{minipage}[t]{.50\linewidth}
    \vspace{0pt}\centering
    \begin{adjustbox}{max width=\linewidth}%
    \begin{tikzpicture}[x=.49cm,y=.49cm,font=\footnotesize,>=Stealth]
      \node at (-1.5,1.55) {(a) Layer representatives};
      \foreach \ell/\xx/\yy/\col in {0/0/-3/petrol,1/-3/-3/brick,2/-3/-6/slate,3/-6/-6/plum}{
        \fill[\col!10] (\xx,\yy) rectangle (\xx+3,\yy+3);
        \draw[step=1,black!22] (\xx,\yy) grid (\xx+3,\yy+3);
        \draw[\col!80,line width=.7pt] (\xx,\yy) rectangle (\xx+3,\yy+3);
        \foreach \a in {0,...,3}{\foreach \b in {0,...,3}{
          \fill[black!80] (\xx+\a,\yy+\b) circle (.9pt);
        }}
        \foreach \a in {1,2,3}{\foreach \b in {1,2,3}{
          \fill[\col] (\xx+\a-.5,\yy+\b-.5) circle (1.4pt);
        }}
      }
      \draw[->,black!60] (-6.35,0)--(3.85,0) node[right] {$x$};
      \draw[->,black!60] (0,-6.35)--(0,.85) node[left] {$y$};
      \foreach \x in {-6,-3,0,3}{\node[above,fill=white,inner sep=.7pt] at (\x,.05) {$\x$};}
      \node[right,fill=white,inner sep=1pt] at (.07,-3) {$-3$};
      \node[right,fill=white,inner sep=1pt] at (.07,-6) {$-6$};
      \node[right,text=petrol] at (3.25,-1.5) {$\ell=0$};
      \node[text=brick,fill=white,inner sep=1pt] at (-1.5,.45) {$\ell=1$};
      \node[below,text=slate] at (-1.5,-6.30) {$\ell=2$};
      \node[left,text=plum] at (-6.25,-4.5) {$\ell=3$};
      \foreach \p in {(.5,-1.5),(1.5,-2.5)}{\draw[petrol,line width=.7pt] \p circle (3.1pt);}
    \end{tikzpicture}%
    \end{adjustbox}
  \end{minipage}
  \begin{minipage}[t]{.48\linewidth}
  	\vspace{0pt}\centering
  	\begin{adjustbox}{max width=\linewidth}%
  	\begin{tikzpicture}[x=.49cm,y=.49cm,font=\footnotesize,>=Stealth]
  		\node at (-1.5,4.55) {(b) A diagonal strip};
  		\begin{scope}
  			\clip (-6,-6) rectangle (3,3);
  			\clip (-9,-12)--(12,9)--(9,12)--(-12,-9)--cycle;
  			\foreach \ell/\col in {0/petrol,1/brick,2/slate,3/plum}{
  				\foreach \k in {-2,-1,0}{
  					\pgfmathsetmacro{\xx}{3*\k}
  					\pgfmathsetmacro{\yy}{-3*(\ell+1)-3*\k}
  					\fill[\col!10] (\xx,\yy) rectangle (\xx+3,\yy+3);
  					\draw[\col!80,line width=.7pt] (\xx,\yy) rectangle (\xx+3,\yy+3);
  				}
  			}
  			\draw[step=1,black!22] (-6,-6) grid (3,3);
  		\end{scope}
  		\foreach \x in {-6,...,3}{\foreach \y in {-6,...,3}{
  				\pgfmathtruncatemacro{\d}{\x-\y}
  				\ifnum\d>-4 \ifnum\d<4
  				\fill[black!80] (\x,\y) circle (.9pt);
  				\fi\fi
  		}}
  		\foreach \ell/\col in {0/petrol,1/brick,2/slate,3/plum}{
  			\foreach \k in {-2,-1,0}{\foreach \a in {1,2,3}{\foreach \b in {1,2,3}{
  						\pgfmathsetmacro{\xx}{\a-.5+3*\k}
  						\pgfmathsetmacro{\yy}{\b-.5-3*(\ell+1)-3*\k}
  						\pgfmathtruncatemacro{\d}{\xx-\yy}
  						\ifnum\d>-4 \ifnum\d<4
  						\fill[\col] (\xx,\yy) circle (1.4pt);
  						\fi\fi
  			}}}
  		}
  		\draw[black!55,densely dashed] (-6,-3)--(0,3);
  		\draw[black!45,densely dashed] (-6,-6)--(3,3);
  		\draw[black!55,densely dashed] (-3,-6)--(3,0);
  		\draw[->,black!60] (-6.35,0)--(3.85,0) node[right] {$x$};
  		\draw[->,black!60] (0,-6.35)--(0,3.85) node[left] {$y$};
  		\foreach \x in {-6,-3,3}{\node[above,fill=white,inner sep=.7pt] at (\x,.05) {$\x$};}
  		\node[above right,fill=white,inner sep=.7pt] at (.05,.05) {$0$};
  		\foreach \y in {-6,-3,3}{\node[right,fill=white,inner sep=.7pt] at (.05,\y) {$\y$};}
  		\node[rotate=45,fill=white,inner sep=1pt] at (-4.65,-1.37) {$x-y=-3$};
  		\node[rotate=45,fill=white,inner sep=1pt] at (-1.35,-4.68) {$x-y=3$};
  		\node[text=petrol] at (-1.65,2.65) {$\ell=0$};
  		\node[text=petrol] at (2.55,-1.05) {$\ell=0$};
  		\node[text=brick,fill=white,inner sep=1pt] at (-1.5,-1.0) {$\ell=1$};
  		\node[text=slate] at (-4.55,.45) {$\ell=2$};
  		\node[text=slate] at (.60,-4.55) {$\ell=2$};
  		\node[text=plum,fill=white,inner sep=1pt] at (-4.5,-4.0) {$\ell=3$};
  		\draw[petrol,line width=.7pt] (-1.5,.5) circle (3.1pt);
  		\draw[petrol,line width=.7pt] (.5,-1.5) circle (3.1pt);
  		\draw[petrol!75] (-1.68,.60)--(-2.10,1.00);
  		\node[above left,text=petrol,fill=white,inner sep=1pt] at (-2.10,1.00) {$u_{210}$};
  		\draw[petrol!75] (.68,-1.60)--(1.10,-2.00);
  		\node[below right,text=petrol,fill=white,inner sep=1pt] at (1.10,-2.00) {$u_{120}$};
  	\end{tikzpicture}%
  	\end{adjustbox}
  \end{minipage}\hfill
  \caption{Layer representatives in the plane.}
  \label{fig:cyl-layerfigure}
\end{figure}
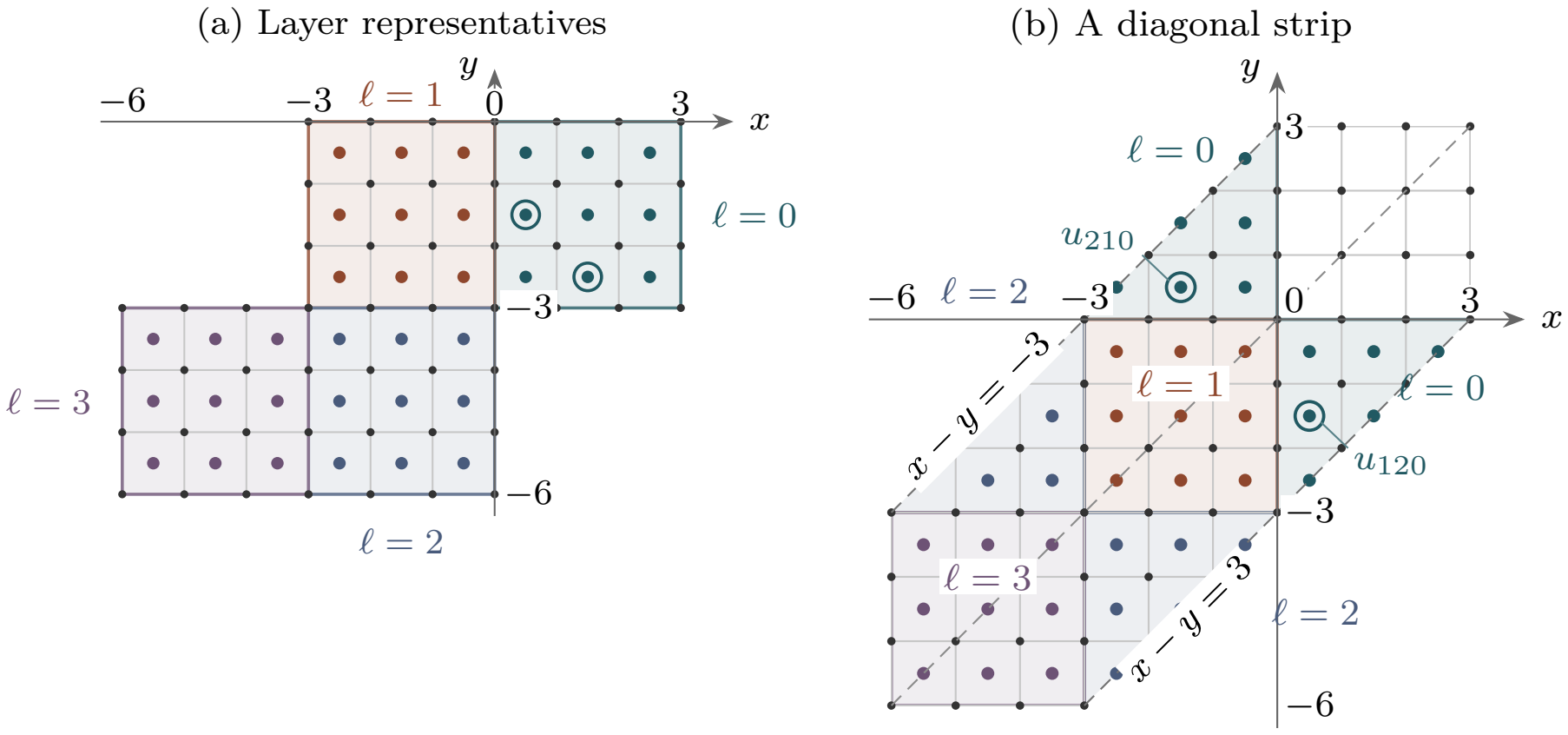

    Within the layer block in \eqref{eq:mod-layers}, transposition followed by the translation above acts as
	\[
	(x,y)\longmapsto\bigl(y+(\ell+1)R,\ x-(\ell+1)R\bigr).
	\]
	Figure~\ref{fig:cyl-layerfigure}(a) shows layers $0,1,2,3$ for $R=3$.  Figure~\ref{fig:cyl-layerfigure}(b) places the same cylinder vertices in $-R\le x-y\le R$. 
	 The circled vertices $u_{210}$ and $u_{120}$ have representatives $(\tfrac32,-\tfrac52)$ and $(\tfrac12,-\tfrac32)$  in (a), exchanged by $(x,y)\mapsto(y,x)$. In  (b), their representatives are $(-\tfrac32,\tfrac12)$ and $(\tfrac12,-\tfrac32)$.
	
	\begin{definition}\label{def:cyl-environment}\label{def:mod-env}
		Let $\mathcal E_R$ be the set of finitely supported {environments on
		$C'_R$} satisfying
		\begin{equation*}
			c_{ab\ell}=0\quad(\ell<0),\qquad
			c_{ab\ell}=c_{ba\ell},\qquad
			c_{aa\ell}\in2\mathbb Z_{\ge0}.
		\end{equation*}
		Thus these environments are supported in $C_R^{\prime-}$, are invariant
		under transposition $\tau$, and have even weights at the seams. Define
		\begin{equation}\label{eq:mod-stats}
			\begin{aligned}
				N(c)&=\frac12\sum_{a,b=1}^{R}\sum_{\ell\ge0}c_{ab\ell},& \qquad 
				W(c)&=\frac12\sum_{a,b=1}^{R}\sum_{\ell\ge0}\ell \cdot c_{ab\ell},\\
				n_a(c)&=\sum_{b=1}^{R}\sum_{\ell\ge0}c_{ab\ell}
				&&(1\le a\le R).
			\end{aligned}
		\end{equation}
	$N(c)$ and $W(c)$ are nonnegative integers and the statistic
	$n_a(c)$ is the total weight with first residue index $a$.	\end{definition}

	\begin{proposition}\label{prop:cyl-foldbijection} 
		The map $I\mapsto c_I$ is a bijection from finite multisets in
		$\mathcal I_R$ to $\mathcal E_R$. It satisfies
		\begin{equation}\label{eq:mod-foldstats}
			\#I=N(c_I),\qquad
			\sum_{[A,B]\in I}(A+B+\sigma)
			=\sigma N(c_I)+RW(c_I)+\sum_{a=1}^{R}(R-a)n_a(c_I).
		\end{equation}
	\end{proposition}
	
	\begin{proof}
		We first prove the bijection.
		For an interval $[A,B] \in \mathcal  I_R$,  $0\le B-A\le R$, write 
		\[
		A=R\alpha+r_A,\qquad B=R\beta+r_B,
		\qquad 0\le r_A,r_B<R.
		\]
		\begingroup\setlength{\emergencystretch}{2em}
Since $A,\allowbreak B\ge0$, $\alpha$ and $\beta$ are nonnegative. Translating the
		representative of $p([A,B])$ by $(\alpha+1)(R,-R)$ gives
		\begin{equation}\label{eq:mod-foldlayers}
			p([A,B])=u_{R-r_A,R-r_B,\alpha+\beta},\qquad
			\tau p([A,B])=u_{R-r_B,R-r_A,\alpha+\beta}.
		\end{equation}
\endgroup
		The image therefore has finite support, vanishes in negative layers, and is
		symmetric. If the two indices coincide, \eqref{eq:cyl-layerprojection} places the vertex on a seam, and \eqref{eq:mod-foldmap} adds two equal contributions there, making its weight even.
		
		For the inverse, choose a layer $\ell\ge0$ and a  pair of
		residues $0\le r\le r'<R$. Write $\ell=2m$ or $2m+1$ and define
		\begin{equation}\label{eq:mod-unfold}
			J(r,r',\ell)=
			\begin{cases}
				[Rm+r,Rm+r'],&\ell=2m,\\
				[Rm+r',R(m+1)+r],&\ell=2m+1.
			\end{cases}
		\end{equation}
		Give this interval multiplicity $c_{R-r,R-r',\ell}$ for $r<r'$,
		and $c_{R-r,R-r,\ell}/2$ for $r=r'$. All multiplicities are
		nonnegative integers by the definition of $\mathcal E_R$ and the intervals 
		fall in $\mathcal I_R$.
		
		To check uniqueness, the inequality $0\le B-A\le R$ forces
		$\beta-\alpha\in\{0,1\}$. If $\alpha+\beta=2m$, the only possibility
		is $\alpha=\beta=m$, and then $r_A\le r_B$. If
		$\alpha+\beta=2m+1$, the only possibility is
		$(\alpha,\beta)=(m,m+1)$, and then $r_A\ge r_B$. These are exactly
		the two cases in \eqref{eq:mod-unfold}. Substituting them into
		\eqref{eq:mod-foldlayers} recovers the prescribed environment. 
		
		 Finally, we prove \eqref{eq:mod-foldstats}. For each $J=[A,B]\in\mathcal I_R$, use the residues and quotients above and put $\ell_J=\alpha+\beta$. Equations~\eqref{eq:mod-foldmap} and \eqref{eq:mod-foldlayers} give
		\[
		\begin{aligned}
		N(c_I)&=\sum_{J\in\mathcal I_R}m_I(J)=\#I,\\
		W(c_I)&=\sum_{J\in\mathcal I_R}m_I(J)\ell_J,\\
		n_a(c_I)&=\sum_{J\in\mathcal I_R}m_I(J)
		\bigl(\mathbf1_{\{a=R-r_A\}}+\mathbf1_{\{a=R-r_B\}}\bigr).
		\end{aligned}
		\]
		  Therefore
		\[
		\begin{aligned}
		&\sigma N(c_I)+RW(c_I)+\sum_{a=1}^{R}(R-a)n_a(c_I)\\
		&\quad=\sum_{J \in\mathcal I_R}m_I(J)
		\bigl(\sigma+R\ell_J+r_A+r_B\bigr)\\
		&\quad=\sum_{J \in\mathcal I_R}m_I(J)(A+B+\sigma)
		=\sum_{[A,B]\in I}(A+B+\sigma).
		\end{aligned}
		\]
		The proof is finished. 
	\end{proof}
	
	For the multiset of Example~\ref{ex:int-example}, the nonzero coordinates are
	\[
	c_{330}=2,\qquad c_{320}=c_{230}=2,\qquad
	c_{331}=2,\qquad c_{110}=2.
	\]
	Thus $N=5$, $W=1$, and $(n_1,n_2,n_3)=(2,2,6)$.
	
	\subsection{Cutting and joining vertex-disjoint loops}	
	We next define loops directly on the dual cylinder $C'_R$ using planar representatives in the Cartesian lattice.
     A \emph{simple loop} is a sequence $P=(u_0,\ldots,u_{2R})$ of vertices of $C'_R$ admitting representatives $(x_k,y_k)\in(\mathbb Z+\tfrac12)^2$, with $u_k=[x_k,y_k]$, such that
   \[
\begin{gathered}
(x_{k+1}-x_k,y_{k+1}-y_k)\in\{(1,0),(0,-1)\}\qquad(0\le k<2R),\\
(x_{2R},y_{2R})=(x_0+R,y_0-R).
\end{gathered}
\]
Each step increases $j$ by one modulo $2R$, so $u_0,\ldots,u_{2R-1}$ are distinct and $u_{2R}=u_0$.
	We exclude the final repeated vertex from the vertex set:
	\[
	V(P)=\{u_0,u_1,\ldots,u_{2R-1}\}.
	\]
	
	Under \eqref{eq:mod-cylcoords}, the strip steps $(j,i)\to(j+1,i-1)$ and
	$(j,i)\to(j+1,i+1)$ become, respectively, a right step and a down step
	in the half-integer lattice on the cylinder $C'_R$. The $2R$ steps consist of $R$ steps of	each kind.
	
	For $h\ge1$, define
	\begin{equation*}
		L_h(c)=
		\max_{\substack{P_1,\ldots,P_h\text{ simple loops}\\
				V(P_r)\cap V(P_t)=\varnothing\ (r\ne t)}}
		\sum_{r=1}^{h}\sum_{u\in V(P_r)}c(u),
		\qquad L_0(c)=0.
	\end{equation*}
	This is IMSS's loop statistic \cite[(1.31a)]{IMSS}.  A visit
	collects all the environment weight at the vertex.

	 When it comes to cut and join operations, we use the  coordinates of the doubled strip $(j,i)$ of	\eqref{eq:mod-cylcoords}, with seams $j=0$ and $j=2R$	identified. 
	
	\begin{theorem}\label{thm:cyl-doubling} 
		For every finite interval multiset $I$ and every integer $h\ge0$,
		\begin{equation*}
			L_h(c_I)=2G_h(I).
		\end{equation*}
	\end{theorem}
	
	\begin{proof}
		The case $h=0$ follows from the definitions. Let $h\ge1$ and take
		any vertex-disjoint family of $h$ loops {$P_1,\ldots,P_h$. Start each loop at its unique vertex with $j=0$ and} cut every loop at each seam
		$j=0,R$. Each loop's first half in
		$0\le j\le R$ becomes a {crossing path, with $s=j+1$ and}
		steps $(s,i)\to(s+1,i\pm1)$. We then reflect the other half {across $j=R$ and reverse its order} to obtain a second {crossing path}. Write the two {families} as
		$\mathcal P^+=(P_1^+,\ldots,P_h^+)$ and
		$\mathcal P^-=(P_1^-,\ldots,P_h^-)$.
		Each family is vertex-disjoint. The two families may intersect after reflection, but their weights are counted separately.
		
		%
		At an interior vertex, the cylinder weight is its strip weight $w$.
		At a seam vertex, the cylinder weight is $2w$, and cutting assigns $w$
		to each of the two paths. It follows from Lemma~\ref{lem:cyl-separation} that
		\[
		\sum_{r=1}^{h}\sum_{u\in V(P_r)}c_I(u)
		=\operatorname{wt}_w(\mathcal P^+)
		+\operatorname{wt}_w(\mathcal P^-)
		\le G_h(I)+G_h(I).
		\]
		
		For the converse, Lemma~\ref{lem:cyl-separation} supplies $h$ vertex-disjoint paths
		$Q_1,\ldots,Q_h$ in $\mathcal S_R^+$ whose total weight is $G_h(I)$. See  Figure~\ref{fig:cyl-overview} for this construction when $h=2$. For each path index $a\in\{1,\ldots,h\}$, write the height function of $Q_a$ as $f_a(s)$ on a single strip. We define heights on the doubled strip by
		\[
		i_a(j)=
		\begin{cases}
			f_a(j+1),&0\le j\le R,\\
			f_a(2R-j+1),&R\le j\le2R.
		\end{cases}
		\]
        Applying the inverse of \eqref{eq:mod-cylcoords} to $(j,i_a(j))$, for $j=0,\ldots,2R$, gives planar representatives with right or down unit steps. The identity $i_a(0)=i_a(2R)$ makes their endpoint displacement $(R,-R)$. Their classes therefore form a loop on $C'_R$.

		These heights define simple loops that are vertex-disjoint in each half strip and on the seams, since the $Q_a$ are vertex-disjoint.
		Interior weights occur in both halves and seam weights are doubled by \eqref{eq:mod-foldmap}. Then the loop family has weight $2G_h(I)$,
		proving the reverse inequality $2G_h(I)\leq L_h(c_I) $. 
	\end{proof}
	
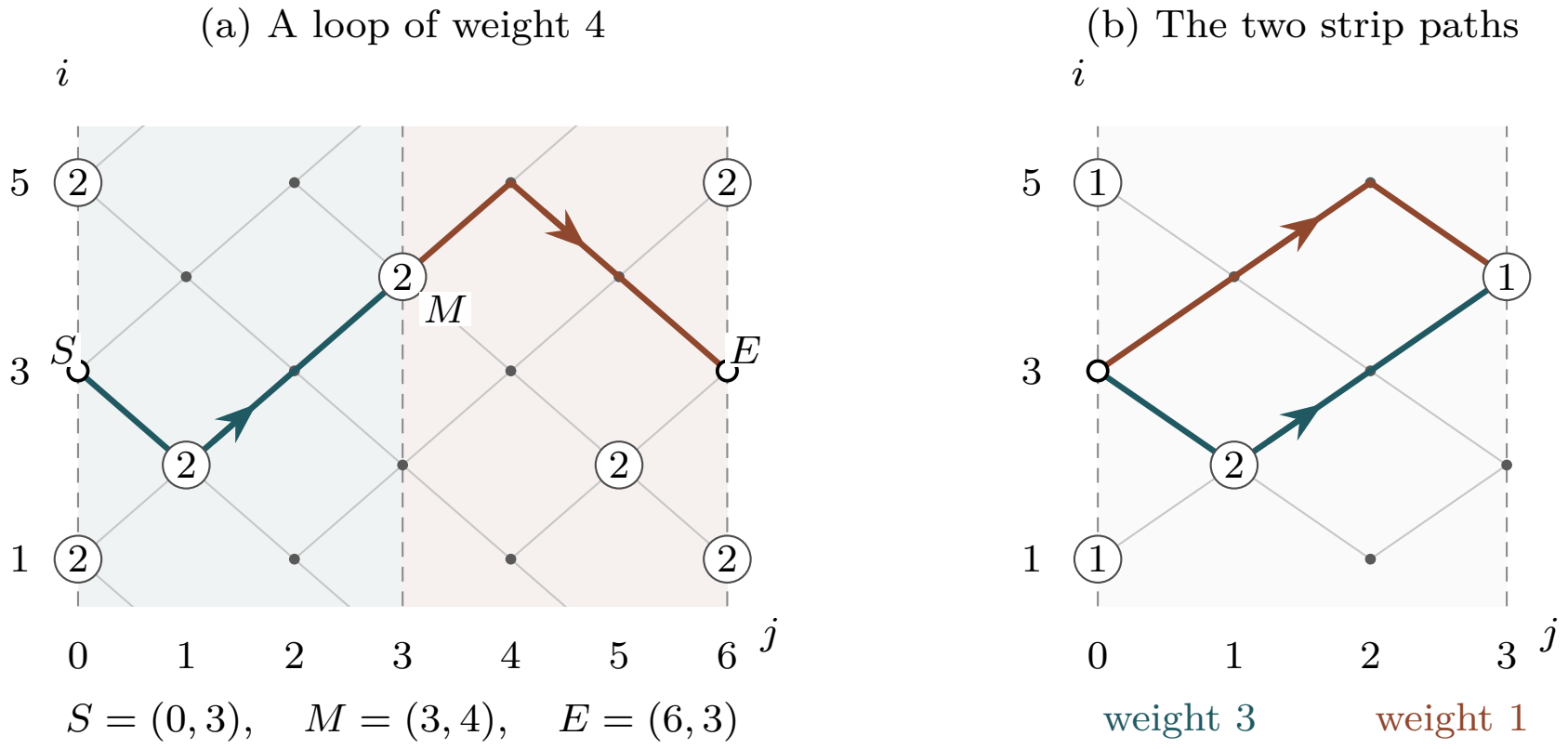
\begin{figure}[ht]
  \centering
  \begin{minipage}[t]{.55\linewidth}
    \vspace{0pt}\centering
    \begin{adjustbox}{max width=\linewidth}%
    \begin{tikzpicture}[x=.77cm,y=.67cm,font=\footnotesize,>=Stealth]
      \node at (3,6.65) {(a) A loop of weight $4$};
      \begin{scope}
        \clip (-.03,.5) rectangle (6.03,5.6);
        \fill[petrol!7] (0,.5) rectangle (3,5.6);
        \fill[brick!8] (3,.5) rectangle (6,5.6);
        \foreach \j in {0,...,5}{\foreach \i in {1,...,5}{
          \pgfmathtruncatemacro{\p}{mod(\j+\i,2)}
          \ifnum\p=1
            \draw[black!22] (\j,\i)--(\j+1,\i+1);
            \draw[black!22] (\j,\i)--(\j+1,\i-1);
          \fi
        }}
        \foreach \j in {0,3,6}{\draw[black!45,densely dashed] (\j,.5)--(\j,5.6);}
        \foreach \j in {0,...,6}{\foreach \i in {1,...,5}{
          \pgfmathtruncatemacro{\p}{mod(\j+\i,2)}
          \ifnum\p=1 \fill[black!65] (\j,\i) circle (1.1pt);\fi
        }}
        \draw[petrol,very thick] (0,3)--(1,2)--(2,3)--(3,4);
        \draw[brick,very thick] (3,4)--(4,5)--(5,4)--(6,3);
        \draw[petrol,very thick,->] (1.25,2.25)--(1.65,2.65);
        \draw[brick,very thick,->] (4.30,4.70)--(4.70,4.30);
      \end{scope}
      \foreach \p in {(0,1),(1,2),(3,4),(5,2),(6,1),(0,5),(6,5)}{
        \node[circle,draw=black!70,fill=white,inner sep=1pt] at \p {$2$};
      }
      \foreach \p in {(0,3),(6,3)}{\filldraw[fill=white,line width=.7pt] \p circle (2pt);}
      \node[above left,fill=white,inner sep=.7pt] at (.03,3.03) {$S$};
      \node[below right,fill=white,inner sep=.7pt] at (3.15,3.85) {$M$};
      \node[above right,fill=white,inner sep=.7pt] at (5.97,3.03) {$E$};
      \foreach \j in {0,...,6}{\node[below] at (\j,.30) {$\j$};}
      \foreach \i in {1,3,5}{\node[left] at (-.28,\i) {$\i$};}
      \node[above] at (-.14,5.85) {$i$};
      \node[right] at (6.15,.20) {$j$};
      \node at (3,-.72) {$S=(0,3),\quad M=(3,4),\quad E=(6,3)$};
    \end{tikzpicture}%
    \end{adjustbox}
  \end{minipage}\hfill
  \begin{minipage}[t]{.43\linewidth}
    \vspace{0pt}\centering
    \begin{adjustbox}{max width=\linewidth}%
    \begin{tikzpicture}[x=.97cm,y=.67cm,font=\footnotesize,>=Stealth]
      \node at (1.5,6.65) {(b) The two strip paths};
      \fill[black!2] (0,.5) rectangle (3,5.6);
      \foreach \j in {0,1,2}{\foreach \i in {1,...,5}{
        \pgfmathtruncatemacro{\p}{mod(\j+\i,2)}
        \ifnum\p=1
          \ifnum\i<5 \draw[black!22] (\j,\i)--(\j+1,\i+1);\fi
          \ifnum\i>1 \draw[black!22] (\j,\i)--(\j+1,\i-1);\fi
        \fi
      }}
      \foreach \j in {0,3}{\draw[black!45,densely dashed] (\j,.5)--(\j,5.6);}
      \foreach \j in {0,...,3}{\foreach \i in {1,...,5}{
        \pgfmathtruncatemacro{\p}{mod(\j+\i,2)}
        \ifnum\p=1 \fill[black!65] (\j,\i) circle (1.1pt);\fi
      }}
      \draw[petrol,very thick] (0,3)--(1,2)--(2,3)--(3,4);
      \draw[brick,very thick] (0,3)--(1,4)--(2,5)--(3,4);
      \draw[petrol,very thick,->] (1.25,2.25)--(1.65,2.65);
      \draw[brick,very thick,->] (1.25,4.25)--(1.65,4.65);
      \foreach \p/\f in {(0,1)/1,(1,2)/2,(3,4)/1,(0,5)/1}{
        \node[circle,draw=black!70,fill=white,inner sep=1pt] at \p {$\f$};
      }
      \filldraw[fill=white,line width=.7pt] (0,3) circle (2pt);
      \foreach \j in {0,...,3}{\node[below] at (\j,.30) {$\j$};}
      \foreach \i in {1,3,5}{\node[left] at (-.28,\i) {$\i$};}
      \node[above] at (-.14,5.85) {$i$};
      \node[right] at (3.12,.20) {$j$};
      \node[text=petrol] at (.60,-.72) {weight $3$};
      \node[text=brick] at (2.60,-.72) {weight $1$};
    \end{tikzpicture}%
    \end{adjustbox}
  \end{minipage}
  \caption{Cutting a loop into two strip paths.}
  \label{fig:cyl-cutfigure}
\end{figure}

	  Figure~\ref{fig:cyl-cutfigure} gives an example of Theorem \ref{thm:cyl-doubling}.


\section{The IMSS correspondence and Hall--Littlewood functions}\label{sec:ext-section}\label{sec:imss}
	
	Imamura, Mucciconi, Sasamoto and
	Scrimshaw \cite{IMSS} associate a finite environment on a  cylinder with tableaux and
	integer parameters. They also identify the maximum loop weights with partial
	sums of a partition  and evaluate the tableau generating function in
	terms of Hall--Littlewood functions. We first describe these objects
	and state the results used  further.
	
	Throughout this section, $R\ge1$ {and the environment $c$ is symmetric, with support in $C_R^{\prime-}$}. We retain the cylinder vertices
	\begin{equation}\label{eq:app-representatives}
		u_{ab\ell}=
		\left[a-\frac12,\ b-\frac12-(\ell+1)R\right],
		\qquad 1\le a,b\le R,\qquad c_{ab\ell}=c(u_{ab\ell}),
	\end{equation}
	For a fixed layer $\ell$, the residue indices $a,b$ determine a square with southwest corner
		$(x,y)=(a-1,b-1-(\ell+1)R)$ in the plane.
	We also retain the statistics $N(c),W(c),n_a(c)$ of
	\eqref{eq:mod-stats}.  The negative half-cylinder $C_R^{\prime-}$ consists
	of the layers $\ell\ge0$. 
	
	\subsection{Signatures, fields, tableaux and IMSS's symmetric result}
	
	As can be seen from the previous discussion, an environment assigns weights to  the centers of lattice squares while the corresponding Fomin field labels the corners with signatures.
	A \emph{signature of length $d$} is a weakly decreasing integer
	sequence $\alpha=(\alpha_1,\ldots,\alpha_d)$ and  negative entries are
	allowed. For two signatures of the same length, write
	\begin{equation}\label{eq:ext-interlacing}
		\alpha\preceq\beta
		\quad\Longleftrightarrow\quad
		\beta_1\ge\alpha_1\ge\beta_2\ge\alpha_2\ge\cdots
		\ge\beta_d\ge\alpha_d.
	\end{equation}
	This is the interlacing convention of \cite[(1.9)]{IMSS}.
	For every integer $j$, put
	$\alpha'_j=\#\{r:\alpha_r\ge j\}$. Then
	\eqref{eq:ext-interlacing} is equivalent to
	$\beta'_j-\alpha'_j\in\{0,1\}$ for every $j\in\mathbb Z$.
	
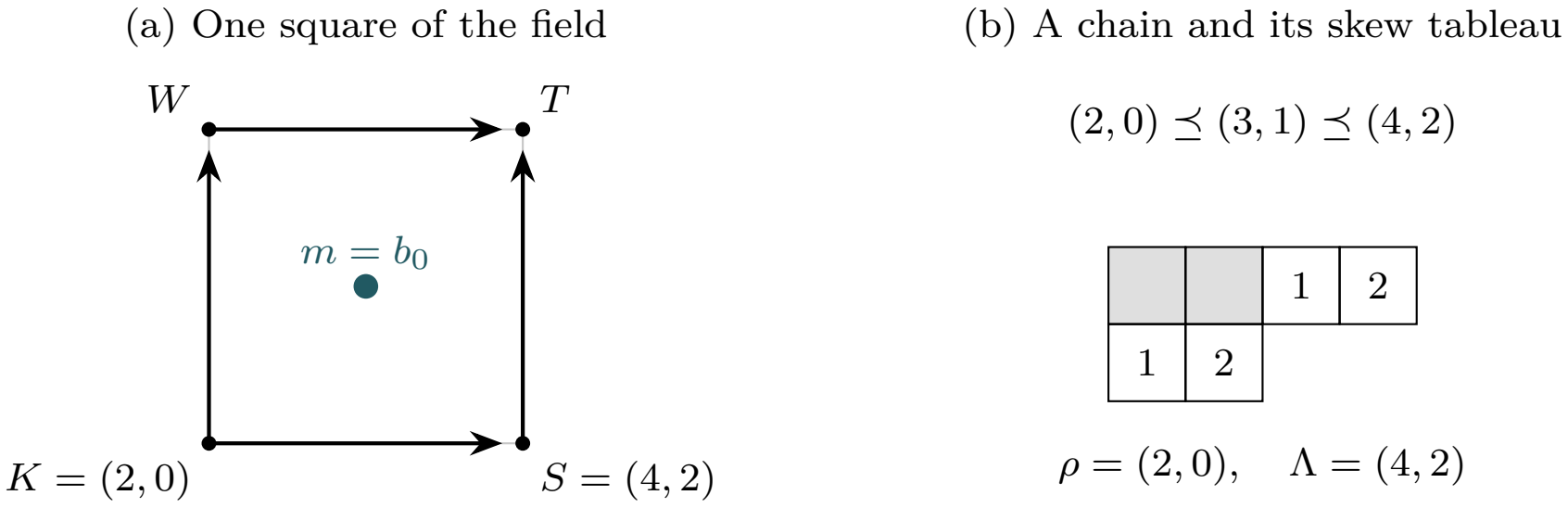
\begin{figure}[ht]
		\centering
		\begin{minipage}[t]{.45\textwidth}
			\centering
			\begin{adjustbox}{max width=\linewidth}%
			\begin{tikzpicture}[baseline=(current bounding box.north),x=1.12cm,y=1.12cm,>=Stealth,font=\footnotesize]
				\draw[gray!45] (0,0) rectangle (2,2);
				\draw[->,thick] (0,0)--(1.87,0);
				\draw[->,thick] (0,0)--(0,1.87);
				\draw[->,thick] (0,2)--(1.87,2);
				\draw[->,thick] (2,0)--(2,1.87);
				\foreach \x/\y in {0/0,2/0,0/2,2/2}{\fill (\x,\y) circle(1.5pt);}
				\fill[petrol] (1,1) circle(2.5pt);
				\node[below left] at(0,0){$K=(2,0)$};
				\node[below right] at(2,0){$S=(4,2)$};
				\node[above left] at(0,2){$W$};
				\node[above right] at(2,2){$T$};
				\node[above,text=petrol] at(1,1){$m=b_0$};
				\node[font=\footnotesize] at(1,2.65){(a) One square of the field};
			\end{tikzpicture}%
			\end{adjustbox}
		\end{minipage}\hfill
		\begin{minipage}[t]{.52\textwidth}
			\centering
			\begin{adjustbox}{max width=\linewidth}%
			\begin{tikzpicture}[baseline=(current bounding box.north),x=.55cm,y=.55cm,font=\footnotesize]
				\node at(2,4.85){(b) A chain and its skew tableau};
				\node at(2,3.6){$(2,0)\preceq(3,1)\preceq(4,2)$};
				\foreach \x in {0,1}{\fill[gray!25] (\x,1) rectangle +(1,1);}
				\foreach \x in {0,1,2,3}{\draw (\x,1) rectangle +(1,1);}
				\foreach \x in {0,1}{\draw (\x,0) rectangle +(1,1);}
				\node at(2.5,1.5){$1$};\node at(3.5,1.5){$2$};
				\node at(.5,.5){$1$};\node at(1.5,.5){$2$};
				\node[below] at(2,-.35){$\rho=(2,0),\quad\Lambda=(4,2)$};
			\end{tikzpicture}%
			\end{adjustbox}
		\end{minipage}
		\caption{A local Fomin rule and an interlacing chain.}
		\label{fig:ext-figfield}
	\end{figure}

	Figure~\ref{fig:ext-figfield} (a) shows the four signatures $K,S,W,T$. 
	When the signatures in an interlacing chain are partitions, the successive differences can be
	recorded by a skew tableau.
	
	For partitions, interlacing says that $\beta/\alpha$ is a horizontal
	strip \cite{Macdonald}: it has at most one cell in each column. Consequently a chain
	of $R$ interlacing steps from $\rho$ to $\Lambda$ encodes a
	semistandard tableau of skew shape $\Lambda/\rho$ with letters
	$1,\ldots,R$. The cells in the $a$th difference receive the label $a$.
	Its rows are weakly increasing and columns are strictly increasing.
	In Figure~\ref{fig:ext-figfield}(b), the grey cells form the inner
	partition $\rho=(2,0)$. The first and second steps add the cells
	labelled $1$ and $2$, respectively, giving outer shape $\Lambda=(4,2)$.
	
	For later use, we give the local rule defining the field, in the
	convention for column insertion of \cite[(1.6)--(1.10)]{IMSS}.
	Let $K,S,W$ be signatures of the same length with
	$K\preceq S$ and $K\preceq W$, and set
	\[
	u_j=S'_j-K'_j,\qquad v_j=W'_j-K'_j\qquad(j\in\mathbb Z).
	\]
	Hence the sequences $u_j,v_j$ take values in
	$\{0,1\}$. {Let $b_j$ be the \emph{carrier load} after column $j$ \cite[Section~1.3]{IMSS}.} We start with $b_j=0$ for all sufficiently negative $j$,
	and proceed in increasing order of $j$ using
	\begin{equation}\label{eq:ext-fullrule}
		\begin{split}
			b_j&=\max\{0,u_j+v_j+b_{j-1}-1\},\\
			T'_j&=S'_j+v_j+b_{j-1}-b_j.
		\end{split}
	\end{equation}
	The centre weight is $m=b_0$
		\cite[Definition~1.2]{IMSS}. 
	In	Figure~\ref{fig:ext-figfield}(a), these signatures satisfy
	$K\preceq S,W\preceq T$.
	
	A \emph{Fomin field of interlacing signatures} is a labeling
	$\mathcal L(x,y)$ of the integer lattice by signatures of a common
	finite length, subject to three conditions \cite[Definition~1.2]{IMSS}: the labels interlace
	along every east and north edge; every unit square obeys
	\eqref{eq:ext-fullrule}, with $(K,S,W,T)=(\mathcal L(x,y),\mathcal L(x+1,y),\mathcal L(x,y+1),\mathcal L(x+1,y+1))$;  the field satisfies
	\begin{equation*}
		\mathcal L(x+R,y-R)=\mathcal L(x,y).
	\end{equation*}
	Its environment is
	obtained by putting the corresponding $b_0$ at every square center.
	
	\begingroup\setlength{\emergencystretch}{2em}
The \emph{kernel} consists of the finite component limits
		$\lim_{x\to-\infty}\allowbreak\mathcal L_j(x,0)$ \cite[(1.27)]{IMSS}.
	We use the field with empty kernel, so if the common length is positive, then
	\begin{equation}\label{eq:app-emptykernel}
		\mathcal L_j(x,0)\longrightarrow-\infty
		\qquad(x\longrightarrow-\infty)
	\end{equation}
\endgroup
	for every component $j$. {The environment and kernel determine a unique
		field \cite[Proposition~1.10]{IMSS}.}
	
	Set
	\begin{equation*}
		\rho=\mathcal L(0,0),\qquad
		\Lambda=\mathcal L(R,0)=\mathcal L(0,R).
	\end{equation*}
	These shapes are partitions by Theorem~\ref{thm:ext-imss}.
	The two coordinate paths from $(0,0)$ to $(R,0)$ and $(0,R)$ give  
	tableaux $P$ and $Q$, respectively, with common inner shape $\rho$ and outer shape $\Lambda$.
	Transposition symmetry makes the two tableaux equal
	\cite[Corollary~9.1]{IMSS}. 
	
	    For a partition $\mu$, let $\operatorname{HWT}(\mu,R)$ denote the set of fillings of its Young diagram with letters $1,\ldots,R$, weakly increasing in every row, with no condition on the columns \cite[Definition~2.5]{IMSS}. In the IMSS correspondence, $\mu$ is determined by
\[
\mathcal L((M+1)R,0)-\mathcal L(MR,0)=\mu
\]
for all sufficiently large integers $M$, with zero parts appended as necessary \cite[Theorem~1.3, (1.15)]{IMSS}. For such $M$, row $j$ of $H$ contains
\[
\mathcal L_j(MR+a,0)-\mathcal L_j(MR+a-1,0)
\]
entries equal to $a$, for $1\le a\le R$. These stabilized row contents define $H$ \cite[Definitions~1.4 and~1.6]{IMSS}.
	 For commuting variables $x_1,\ldots,x_R$ and such a tableau
		$H$, write
	\begin{equation*}
		n_a(H)=\#\{\text{cells of }H\text{ containing }a\},\qquad
		x^H=\prod_{a=1}^{R}x_a^{n_a(H)}.
	\end{equation*}
	
	\begin{example}\label{ex:app-fieldexample}
		Take $R=3$, the same environment as in Figure \ref{fig:cyl-overview},
		and the empty kernel. Figure~\ref{fig:app-figfieldexample} shows the
		resulting field $\mathcal L$ and the tableaux $P=Q$ and $H$. Here
		\[
		\rho=\mathcal L(0,0)=(2,0),\qquad
		\Lambda=\mathcal L(3,0)=\mathcal L(0,3)=(10,2).
		\]
		\begin{figure}[ht]
			\centering
			\begin{minipage}[t]{.65\textwidth}
				\vspace{0pt}
				\centering
				\begin{adjustbox}{max width=\linewidth}%
				\begin{tikzpicture}[
					x=1.12cm,
					y=1.12cm,
					font=\footnotesize,
					fieldlabel/.style={
						fill=white,
						inner sep=1.4pt
					},
					fieldorigin/.style={
						fill=petrol!10,
						draw=petrol,
						inner sep=2pt
					},
					fieldouter/.style={
						fill=brick!8,
						draw=brick,
						inner sep=2pt
					},
					fieldweight/.style={
						circle,
						draw=petrol,
						fill=white,
						inner sep=1pt,
						font=\tiny
					}
					]
					
					\begin{scope}
						\clip (-1,-1) rectangle (3,3);
						\fill[petrol!7] (-10,-10)--(10,10)--(10,13)--(-10,-7)--cycle;
						\fill[brick!8] (-10,-10)--(10,10)--(10,7)--(-10,-13)--cycle;
						\foreach \d in {-3,0,3}{
							\draw[black!45,densely dashed] (-8,{-8-\d})--(8,{8-\d});
						}
					\end{scope}
					\draw[->,black!55] (-1.3,0)--(3.65,0) node[right] {$x$};
					\draw[->,black!55] (0,-1.3)--(0,3.60) node[above] {$y$};
					\foreach \x in {-1,0,1,2,3}
					\draw[black!18] (\x,-1)--(\x,3);
					\foreach \y in {-1,0,1,2,3}
					\draw[black!18] (-1,\y)--(3,\y);
					
					\draw[petrol,very thick,-{Stealth[length=1.5mm]}]
					(0,0)--(2.83,0);
					\draw[brick,very thick,-{Stealth[length=1.5mm]}]
					(0,0)--(0,2.80);
					
					\foreach \x/\y/\col in {-0.5/-0.5/brick,1.5/-0.5/petrol,2.5/-0.5/petrol,-0.5/1.5/petrol,-0.5/2.5/petrol}{
						\node[fieldweight,draw=\col] at (\x,\y) {$2$};
					}
					
					\node[fieldlabel] at (-1,-1) {$(0,-10)$};
					\node[fieldlabel] at ( 0,-1) {$(0,-4)$};
					\node[fieldlabel] at ( 1,-1) {$(2,-4)$};
					\node[fieldlabel] at ( 2,-1) {$(2,-2)$};
					\node[fieldlabel] at ( 3,-1) {$(4,2)$};
					
					\node[fieldlabel]  at (-1,0) {$(0,-4)$};
					\node[fieldorigin] at ( 0,0) {$(2,0)$};
					\node[fieldlabel]  at ( 1,0) {$(4,0)$};
					\node[fieldlabel]  at ( 2,0) {$(4,2)$};
					\node[fieldouter]  at ( 3,0) {$(10,2)$};
					
					\node[fieldlabel] at (-1,1) {$(2,-4)$};
					\node[fieldlabel] at ( 0,1) {$(4,0)$};
					\node[fieldlabel] at ( 1,1) {$(6,0)$};
					\node[fieldlabel] at ( 2,1) {$(6,2)$};
					\node[fieldlabel] at ( 3,1) {$(12,2)$};
					
					\node[fieldlabel] at (-1,2) {$(2,-2)$};
					\node[fieldlabel] at ( 0,2) {$(4,2)$};
					\node[fieldlabel] at ( 1,2) {$(6,2)$};
					\node[fieldlabel] at ( 2,2) {$(6,4)$};
					\node[fieldlabel] at ( 3,2) {$(12,4)$};
					
					\node[fieldlabel] at (-1,3) {$(4,2)$};
					\node[fieldouter] at ( 0,3) {$(10,2)$};
					\node[fieldlabel] at ( 1,3) {$(12,2)$};
					\node[fieldlabel] at ( 2,3) {$(12,4)$};
					\node[fieldlabel] at ( 3,3) {$(18,4)$};
					
					\node[below,text=petrol] at (0,-.19) {$\rho$};
					\node[below,fill=white,inner sep=.7pt,text=brick] at (3,-.22) {$\Lambda$};
					\node[above,fill=white,inner sep=.7pt,text=brick] at (-.38,3.23) {$\Lambda$};
					
					\foreach \x in {-1,0,1,2,3}
					\node[below] at (\x,-1.30) {$\x$};
					\foreach \y in {-1,0,1,2,3}
					\node[left] at (-1.50,\y) {$\y$};
					
					
					\node[font=\footnotesize] at (1,4.10)
					{(a) $\mathcal L(x,y)$};
					
				\end{tikzpicture}%
				\end{adjustbox}
			\end{minipage}\hfill
			\begin{minipage}[t]{.32\textwidth}
				\vspace{0pt}
				\centering
				\begin{adjustbox}{max width=\linewidth}%
				\begin{tikzpicture}[
					x=.36cm,
					y=.36cm,
					font=\footnotesize
					]
					
					\node[font=\footnotesize] at (5,7.40) {(b) $P=Q$};
					
					\foreach \x in {0,1}
					\fill[petrol!15] (\x,5) rectangle +(1,1);
					
					\foreach \x in {0,...,9}
					\draw[black!65] (\x,5) rectangle +(1,1);
					\foreach \x in {0,1}
					\draw[black!65] (\x,4) rectangle +(1,1);
					
					\foreach \x/\a in {
						2/1,3/1,
						4/3,5/3,6/3,7/3,8/3,9/3
					}{
						\node at (\x+.5,5.5) {$\a$};
					}
					\node at (.5,4.5) {$2$};
					\node at (1.5,4.5) {$2$};
					
					\node at (5,2.45)
					{$\Lambda/\rho=(10,2)/(2,0)$};
					
				\end{tikzpicture}%
				\end{adjustbox}
				\begin{adjustbox}{max width=\linewidth}%
				\begin{tikzpicture}[
					x=.36cm,
					y=.36cm,
					font=\footnotesize
					]
					\node[font=\footnotesize] at (4,7.40)
					{(c) $H$ of shape $(8,2)$};
					
					\foreach \x in {0,...,7}
					\draw[black!65] (\x,5) rectangle +(1,1);
					\foreach \x in {0,1}
					\draw[black!65] (\x,4) rectangle +(1,1);
					
					\foreach \x/\a in {
						0/1,1/1,
						2/3,3/3,4/3,5/3,6/3,7/3
					}{
						\node at (\x+.5,5.5) {$\a$};
					}
					\node at (.5,4.5) {$2$};
					\node at (1.5,4.5) {$2$};
					
				\end{tikzpicture}%
				\end{adjustbox}
			\end{minipage}
			
			\caption{The field $\mathcal L$ and the tableaux $P=Q$ and $H$. }
			\label{fig:app-figfieldexample}
		\end{figure}
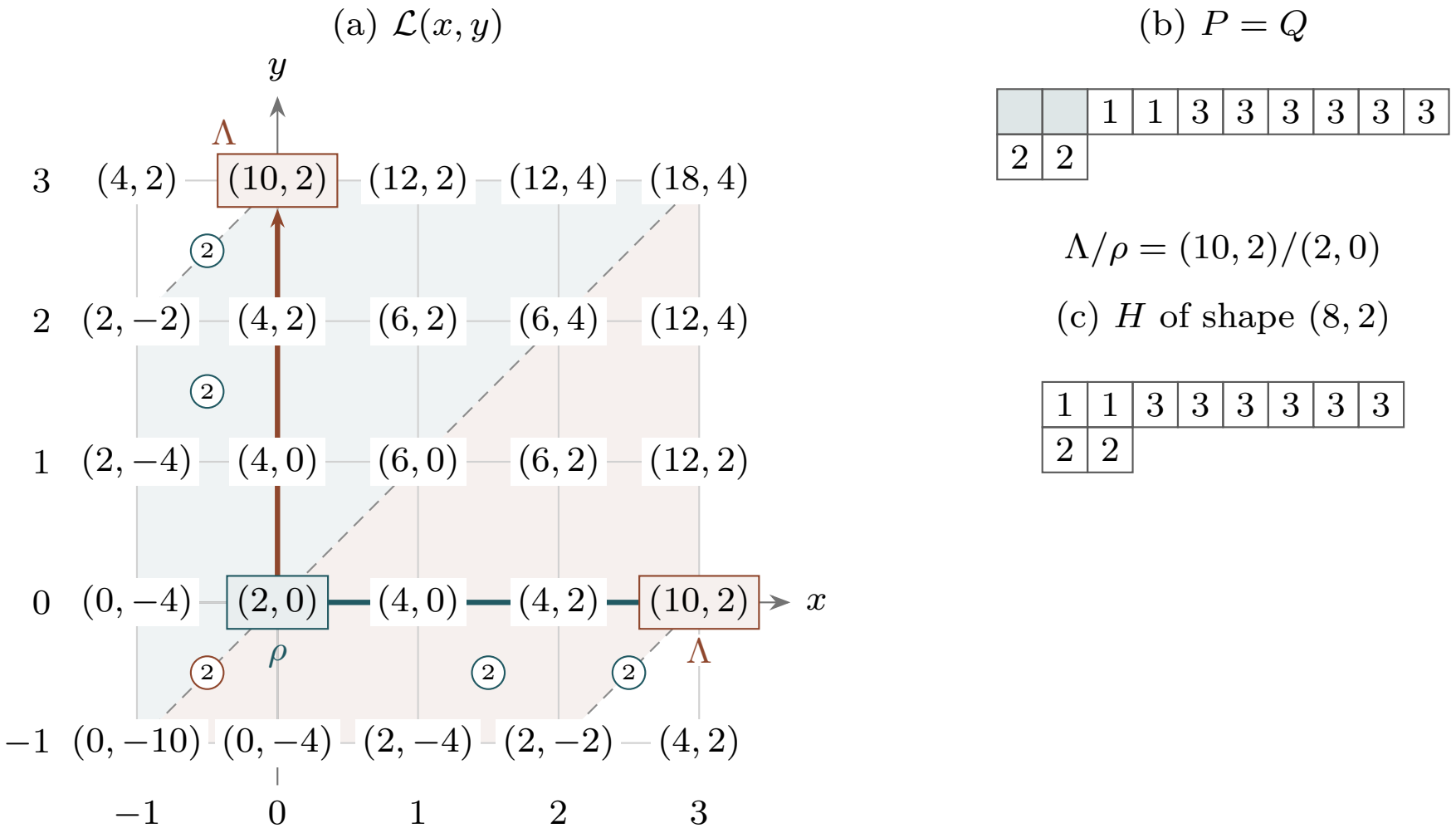
	\end{example}

\begin{figure}[ht]
		\centering
		\begin{adjustbox}{max width=\linewidth}%
		\begin{tikzpicture}[x=.62cm,y=.62cm,font=\footnotesize,>=Stealth]
			\foreach \x in {0,1,2,3}{\draw (\x,2) rectangle +(1,1);\draw (\x,1) rectangle +(1,1);}
			\foreach \x in {0,1}{\draw (\x,0) rectangle +(1,1);}
			\foreach \x/\a in {.5/1,1.5/1,2.5/2,3.5/3}{\node at(\x,2.5){$\a$};}
			\foreach \x/\a in {.5/1,1.5/1,2.5/1,3.5/2}{\node at(\x,1.5){$\a$};}
			\node at(.5,.5){$1$};\node at(1.5,.5){$3$};
			\node[above] at(2,3.35){$H\in\operatorname{HWT}((4,4,2),3)$};
			\node at(5.2,2.5){$\kappa_1=6$};
			\node at(5.2,1.5){$\kappa_2=2$};
			\node at(5.2,.5){$\kappa_3=4$};
			\draw[decorate,decoration={brace,amplitude=4pt}] (6.1,2.95)--(6.1,1.05);
			\node[right,align=left] at(6.35,2){equal row lengths:\\$\kappa_1\ge\kappa_2$};
			\node[right] at(6.35,.5){a separate block};
			\node[below] at(4,-.6){$(n_1(H),n_2(H),n_3(H))=(6,2,2)$};
		\end{tikzpicture}%
		\end{adjustbox}
		\caption{A horizontally weak tableau with an even rigging.}
		\label{fig:ext-figtableau}
	\end{figure}
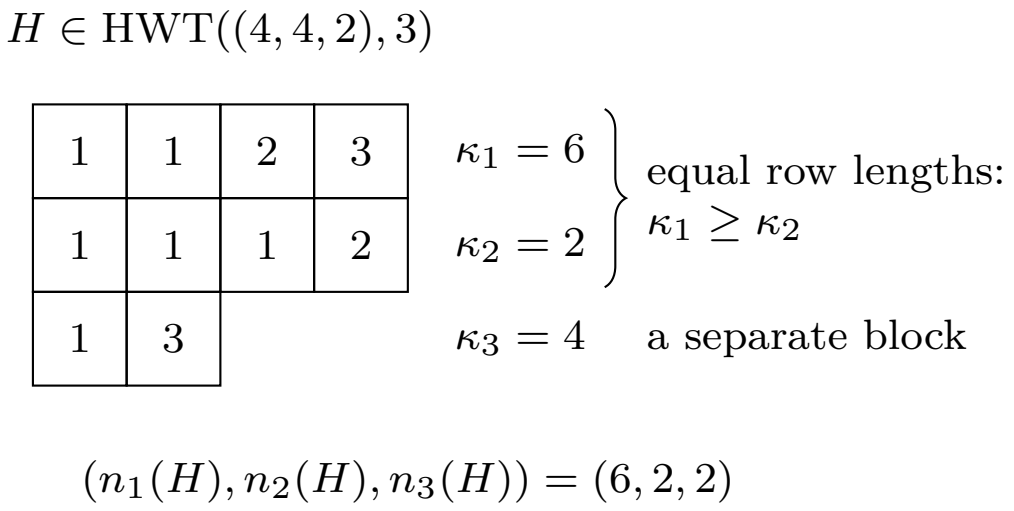

	The nonnegative \emph{riggings} of $\mu$ form the set
	\cite[(1.22b)]{IMSS}: 
	\begin{equation*}
		K_+(\mu)=\left\{\kappa\in\mathbb Z_{\ge0}^{\ell(\mu)}:
		\mu_j=\mu_{j+1}\Longrightarrow\kappa_j\ge\kappa_{j+1}{\quad(1\le j<\ell(\mu))}\right\}.
	\end{equation*}
	The rigging entries are weakly decreasing
	within every block of equal row lengths but no order is required across
	two different blocks. Figure~\ref{fig:ext-figtableau} displays this
	condition for the shape $(4,4,2)$.  
	
	\Needspace{7\baselineskip}
	The \emph{dual global energy} is the statistic
	$D':\operatorname{HWT}(\mu,R)\longrightarrow\mathbb Z_{\ge0}$
	defined in \cite[Definition~5.17]{IMSS}. It vanishes precisely when
	$H$ is semistandard \cite[Section~1.6]{IMSS}, so the tableau in
	Figure~\ref{fig:ext-figtableau} has positive energy.

	
	For a finite integer vector $\gamma$, write $o(\gamma)$ for the number
	of its odd entries, and write $|\gamma|=\sum_j\gamma_j$ when its
	entries are nonnegative. Given a partition $\mu$, define
	\begin{equation*}
		\begin{aligned}
			&	b_\mu(t)=\prod_{r\ge1}(t;t)_{m_r(\mu)},\qquad
			m_r(\mu)=\#\{j:\mu_j=r\}\quad(r\ge1),\\
			&	Q_\mu(X;t)=b_\mu(t)P_\mu(X;t),
		\end{aligned}
	\end{equation*}
	where  $X=(x_1,\cdots,x_R)$. This is Macdonald's $P/Q$ normalization
	\cite[Chapter~III, \S2]{Macdonald}.
	We then  set
	\begin{equation*}
		Q'_\mu(X;t)=Q_\mu\!\left[\frac{X}{1-t};t\right].
	\end{equation*}
	Here $X/(1-t)$ denotes the alphabet
		$\{x_at^r:1\le a\le R,\ r\ge0\}$.
	The functions $Q'_\mu$ are the transformed Hall--Littlewood functions in the
	convention of \cite[Definition~10.1 and Remark~10.3]{IMSS}.
	
	\begin{theorem}[The symmetric case of IMSS]\label{thm:ext-imss}
		For $R\ge1$, finitely supported environments
			$c:C'_R\to\mathbb Z_{\ge0}$ satisfying $c=c\circ\tau$ 
		are in bijection with pairs
		\begin{equation}\label{eq:ext-symmetricmap}
			c\longleftrightarrow(H,\kappa)\in
			\bigsqcup_{\mu}
			\operatorname{HWT}(\mu,R)\times K_+(\mu).
		\end{equation}
		Let $\mu$ be the shape of $H$, and let $\rho,\Lambda$ be the inner
		and outer shapes of the field associated with $c$ with empty kernel.
		Then $\rho,\Lambda$ are partitions, and the following statements hold:
		\begin{align}
			&	L_h(c)=\mu_1+\cdots+\mu_h\qquad(h\ge1),&
			n_a(c)&=n_a(H)\qquad(1\le a\le R),
			\label{eq:ext-shapecontent}\\
			&	o(\rho)=o(\kappa),&
			o(\Lambda)&=o(\kappa+\mu),
			\label{eq:app-externalparity}\\
			&	|\rho|=2D'(H)+|\kappa|.&&
			\label{eq:ext-innerenergy}
		\end{align}
		Missing parts of $\mu$ are zero, and the vector sum in
		\eqref{eq:app-externalparity} is componentwise. For every partition $\mu$,
		\begin{equation}\label{eq:ext-energyhl}
			\sum_{H\in\operatorname{HWT}(\mu,R)}t^{D'(H)}x^H
			=Q'_\mu(X;t).
		\end{equation}
		\end{theorem}
	
	The bijection and its support restriction follow from
	\cite[Theorem~1.11(IV) and Theorem~9.3]{IMSS}, with
	period $n=R$. The identities in \eqref{eq:ext-shapecontent} are given in
	\cite[Theorem~1.11(I)--(II)]{IMSS}.
	IMSS's Theorem~1.11 also identifies this environment correspondence with the
	composition of Proposition~1.10 and Theorem~1.7. Hence the {choice of empty kernel} gives the same $(H,\kappa)$ as \eqref{eq:ext-symmetricmap}.
	The fact that $\rho,\Lambda$ are partitions and \eqref{eq:app-externalparity} follow from
	\cite[Theorem~9.2 and (9.3)]{IMSS}, and
	\eqref{eq:ext-innerenergy} is
	\cite[(1.25)]{IMSS} in the symmetric case with
	empty kernel. Finally, \eqref{eq:ext-energyhl} follows from
	\cite[Definition~10.1, (10.1), and Remark~10.3]{IMSS}.
    
    To restrict Theorem~\ref{thm:ext-imss} to $\mathcal E_R$, we characterize even weights at the vertices fixed by $\tau$, which lie on the two reflection axes.

	\subsection{Even weights on reflection axes}
	\label{sec:app-coordinates}
	
	For a signature $L$ define
	\[
	V(L)=\sum_r\max(L_r,0)=\sum_{j\ge1}L'_j,
	\qquad
	o_+(L)=\sum_{j\ge1}(-1)^{j-1}L'_j.
	\]
	Thus $o_+(L)$ counts the positive odd entries of $L$.
	If $L$ is a partition, $V(L)=|L|$	and $o_+(L)=o(L)$.
	
	In a square with corner signatures $K,S,W,T$ and center weight $m$,
	restricting \eqref{eq:ext-fullrule} to positive column indices $j$ gives
	\begin{equation}\label{eq:app-localrule}
		\begin{split}
			&	b_0=m,\\
			&	b_j=\max\{0,u_j+v_j+b_{j-1}-1\},\\
			&	T'_j-S'_j=v_j+b_{j-1}-b_j\qquad(j\ge1).
		\end{split}
	\end{equation}
	For large $j$, $u_j=v_j=0$ since the signatures $K,S,W$ have finite length,  and
		$b_j=\max \{0,b_{j-1}-1 \} $, so the carrier load eventually becomes $0$.

	\begin{lemma}\label{lem:app-localparity}
		If $S=W$, then
		\begin{equation}\label{eq:app-localparityeq}
			o_+(T)-o_+(K)=\mathbf1_{\{m\text{ is odd}\}}.
		\end{equation}
	\end{lemma}
	
	\begin{proof}
		Write $u_j=v_j=a_j$. If $a_j=1$, $b_{j}$ increases by one.
		If $a_j=0$, it decreases by one when positive and remains zero
		otherwise. In these three cases, respectively,
		\eqref{eq:app-localrule} gives
		\[
		T'_j-K'_j=2a_j+b_{j-1}-b_j=|b_j-b_{j-1}|.
		\]
		Let $j_0\ge0$ be the first index at which $b_{j_0}=0$, with $j_0=0$
		when $m=0$. {The first $j_0$ increments are $\pm1$ and sum to $-m$,
			so $j_0\equiv m\pmod2$. Each later sequence of nonzero steps from zero
			to zero has the same number of increasing and decreasing steps, so its alternating sum of $|b_j-b_{j-1}|$
			vanishes. Steps remaining at zero contribute nothing.}
		It follows that
		\[
		\begin{split}
			o_+(T)-o_+(K)
			&=\sum_{j\ge1}(-1)^{j-1}|b_j-b_{j-1}|\\
			&=\sum_{j=1}^{j_0}(-1)^{j-1}
			=\mathbf1_{\{m\text{ is odd}\}}.
		\end{split}
		\]
	\end{proof}
	
	For example, take $K=(1,-m)$ and $S=W=(2,0)$, with $m=1$ or $2$.
	The carrier loads through the final return to zero are
	\[
	\begin{array}{c|c|c|c}
		m&{(b_0,b_1,\ldots)} 
		&T&o_+(T)-o_+(K)\\ \hline
		1&(1,0,1,0)&(3,1)&1\\
		2&(2,1,2,1,0)&(4,1)&0.
	\end{array}
	\]
	
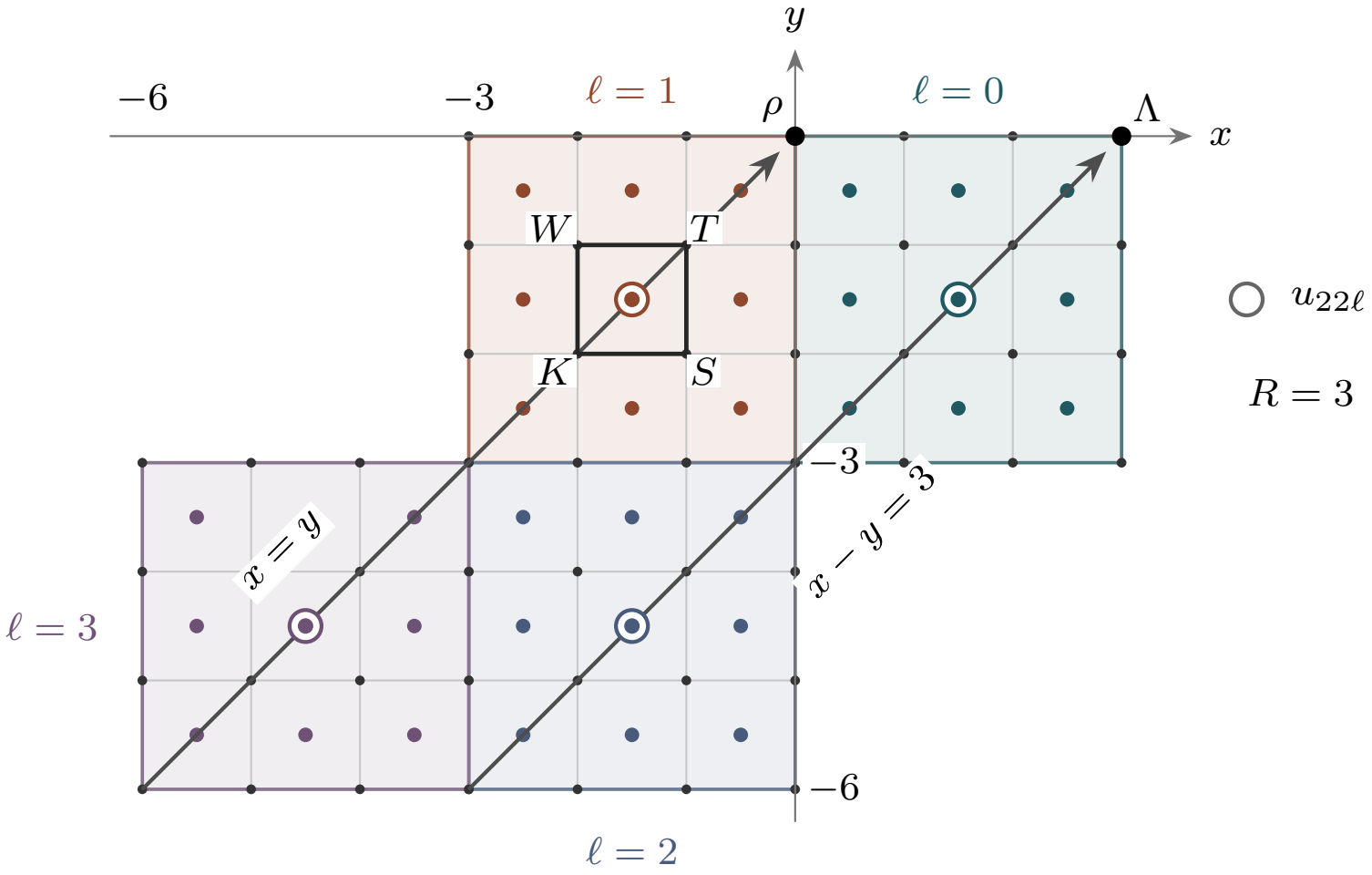
\begin{figure}[htbp]
  \centering
  \begin{adjustbox}{max width=\linewidth}%
  \begin{tikzpicture}[x=.79cm,y=.79cm,font=\footnotesize,>=Stealth]
    \foreach \ell/\xx/\yy/\col in {0/0/-3/petrol,1/-3/-3/brick,2/-3/-6/slate,3/-6/-6/plum}{
      \fill[\col!10] (\xx,\yy) rectangle (\xx+3,\yy+3);
      \draw[step=1,black!22] (\xx,\yy) grid (\xx+3,\yy+3);
      \draw[\col!80,line width=.7pt] (\xx,\yy) rectangle (\xx+3,\yy+3);
      \foreach \a in {0,...,3}{\foreach \b in {0,...,3}{
        \fill[black!80] (\xx+\a,\yy+\b) circle (1pt);
      }}
      \foreach \a in {1,2,3}{\foreach \b in {1,2,3}{
        \fill[\col] (\xx+\a-.5,\yy+\b-.5) circle (1.5pt);
      }}
    }
    \draw[->,black!55] (-6.3,0)--(3.65,0) node[right] {$x$};
    \draw[->,black!55] (0,-6.3)--(0,.8) node[above] {$y$};
    \foreach \x in {-6,-3}{\node[above] at (\x,.05) {$\x$};}
    \node[right,fill=white,inner sep=1pt] at (.06,-3) {$-3$};
    \node[right,fill=white,inner sep=1pt] at (.06,-6) {$-6$};
    \draw[black!70,line width=.8pt,->] (-6,-6)--(-.14,-.14);
    \draw[black!70,line width=.8pt,->] (-3,-6)--(2.86,-.14);
    \node[rotate=45,fill=white,inner sep=1.2pt] at (-4.70,-3.83) {$x=y$};
    \node[rotate=45,fill=white,inner sep=1.2pt] at (.70,-3.65) {$x-y=3$};
    \foreach \xx/\yy/\col in {1.5/-1.5/petrol,-1.5/-1.5/brick,-1.5/-4.5/slate,-4.5/-4.5/plum}{
      \draw[\col,line width=.8pt,fill=white] (\xx,\yy) circle (3.3pt);
      \fill[\col] (\xx,\yy) circle (1.6pt);
    }
    \draw[black!85,line width=.9pt] (-2,-2) rectangle (-1,-1);
    \node[below left,fill=white,inner sep=.6pt] at (-2,-2) {$K$};
    \node[below right,fill=white,inner sep=.6pt] at (-1,-2) {$S$};
    \node[above left,fill=white,inner sep=.6pt] at (-2,-1) {$W$};
    \node[above right,fill=white,inner sep=.6pt] at (-1,-1) {$T$};
    \fill (0,0) circle (2pt);
    \fill (3,0) circle (2pt);
    \node[above left,fill=white,inner sep=1pt] at (-.06,.08) {$\rho$};
    \node[above right,fill=white,inner sep=1pt] at (3.05,.08) {$\Lambda$};
    \node[text=petrol] at (1.5,.43) {$\ell=0$};
    \node[text=brick] at (-1.5,.43) {$\ell=1$};
    \node[below,text=slate] at (-1.5,-6.28) {$\ell=2$};
    \node[left,text=plum] at (-6.25,-4.5) {$\ell=3$};
    \draw[black!60,fill=white,line width=.8pt] (4.15,-1.5) circle (3.3pt);
    \node[right] at (4.40,-1.5) {$u_{22\ell}$};
    \node[anchor=west] at (4.0,-2.35) {$R=3$};
  \end{tikzpicture}%
  \end{adjustbox}
  \caption{Layers and reflection axes.}
  \label{fig:ext-figaxes}
\end{figure}

	The two reflection axes on the cylinder are represented by $x=y$ and $x-y=R$.
	In the {coordinates of the doubled strip} of \eqref{eq:mod-cylcoords}, their
	images on the cylinder are $j=R$ and $j=0$, respectively.
	Figure~\ref{fig:ext-figaxes} shows these axes in the $(x,y)$-plane with $R=3$, using the translated representatives and layer colours of Figure~\ref{fig:cyl-layerfigure}(a). The four circled centres represent $u_{22\ell}$ for  $0\le\ell\le3$ and the square centred at $u_{221}$ has corner labels $K,S,W,T$.

	\begin{lemma}\label{lem:app-parity}
		Let $c$ be a finitely supported symmetric environment on $C'_R$ and 
		let $\rho,\Lambda$ be the partitions in Theorem~\ref{thm:ext-imss}. Then
		\begin{equation}\label{eq:app-wallcounts}
			\begin{split}
				o(\rho)&=\sum_{a=1}^{R}
				\sum_{\substack{\ell\ge0\\\ell\text{ odd}}}
				\mathbf1_{\{c_{aa\ell}\text{ is odd}\}},\\
				o(\Lambda)&=\sum_{a=1}^{R}
				\sum_{\substack{\ell\ge0\\\ell\text{ even}}}
				\mathbf1_{\{c_{aa\ell}\text{ is odd}\}}.
			\end{split}
		\end{equation}
		Consequently,
		\begin{equation}\label{eq:app-parityiff}
			c_{aa\ell}\in2\mathbb Z_{\ge0}\text{ for all }a,\ell
			\quad\Longleftrightarrow\quad
			\mu_j,\kappa_j\in2\mathbb Z_{\ge0}\text{ for all }j.
		\end{equation}
	\end{lemma}
	
	\begin{proof}
	  By \cite[Corollary~9.1]{IMSS}, the symmetric environment $c$, together with the empty kernel, corresponds to a pair $(P,P)$. The field determined by this pair is invariant under interchanging the two axes, by the symmetry of \eqref{eq:ext-fullrule}. Thus $\mathcal L(x,y)=\mathcal L(y,x)$.
		
		The reflections $(x,y)\mapsto(y,x)$ and
		$(x,y)\mapsto(y+R,x-R)$ show that the 
		 fixed lines on the cylinder are $x=y$ and $x-y=R$.
		On a square centered on either fixed line, the reflection exchanges
		$S$ and $W$, so $S=W$ and \eqref{eq:app-localparityeq} applies.
		
	  For sufficiently large \(M\), summing \eqref{eq:app-localparityeq} along the two axes gives
	 {\small\[
			\begin{aligned}
				&\sum_{k=-MR}^{-1}
				\Bigl[
				o_+\bigl(\mathcal L(k+1,k+1)\bigr)
				-o_+\bigl(\mathcal L(k,k)\bigr)
				\Bigr]\\
				&\quad{}=o_+\bigl(\mathcal L(0,0)\bigr)
				-o_+\bigl(\mathcal L(-MR,-MR)\bigr)
				=o(\rho),\\[4pt]
				&\sum_{k=-MR}^{-1}
				\Bigl[
				o_+\bigl(\mathcal L(R+k+1,k+1)\bigr)
				-o_+\bigl(\mathcal L(R+k,k)\bigr)
				\Bigr]\\
				&\quad{}=o_+\bigl(\mathcal L(R,0)\bigr)
				-o_+\bigl(\mathcal L(R-MR,-MR)\bigr)
				=o(\Lambda).
			\end{aligned}
		\]}
		\begingroup\setlength{\emergencystretch}{2em}
We have applied the relations $\mathcal L(-MR,-MR)=\allowbreak\mathcal L(-2MR,0)$, 
			$\mathcal L(R-MR,-MR)=\allowbreak\mathcal L(R-2MR,0)$, and \(o_+(\rho)=o(\rho)\), \(o_+(\Lambda)=o(\Lambda)\)
		because \(\rho\) and \(\Lambda\) are partitions.
\par\endgroup
		
		The representatives of $u_{aa\ell}$ are
		\begin{equation*}
			(x,y)=
			\left(a-\tfrac12+dR,\,
			a-\tfrac12-(\ell+1)R-dR\right),
			\qquad d\in\mathbb Z.
		\end{equation*}
		For $\ell\ge0$, the condition $x=y$ gives $d=-(\ell+1)/2$.
		This is an integer exactly when $\ell$ is odd, and then $x=y<0$.
		The condition $x-y=R$ gives $d=-\ell/2$. This is an integer exactly
		when $\ell$ is even, and then $x<R$ and $y<0$.   Together with
		\eqref{eq:app-localparityeq}, this proves
		\eqref{eq:app-wallcounts}.
		
		For the entries $c_{aa\ell}$ on the two reflection axes, the two sums of \eqref{eq:app-wallcounts} 
			count the odd weights in odd and even layers, respectively, and
			therefore vanish exactly when their weights are even.
		By \eqref{eq:app-externalparity}, their vanishing is equivalent to
		both $\kappa$ and $\kappa+\mu$ having even entries. Since
		$\mu=(\kappa+\mu)-\kappa$, this is equivalent to both $\kappa$
		and $\mu$ having even entries, proving \eqref{eq:app-parityiff}.
	\end{proof}
	
	
	Finally, we can {relate} the statistics $N(c),W(c)$ of
	\eqref{eq:mod-stats} to $|\rho|$ and $|\Lambda|$.

	
	\begin{lemma}\label{lem:app-volume}
		For $c,\rho,\Lambda$ as in Lemma~\ref{lem:app-parity}, in the coordinates \eqref{eq:app-representatives},
		\begin{equation}\label{eq:app-volumeidentities}
			|\rho|=\sum_{a,b=1}^{R}\sum_{\ell\ge0}\ell c_{ab\ell},
			\qquad
			|\Lambda|=\sum_{a,b=1}^{R}\sum_{\ell\ge0}(\ell+1)c_{ab\ell}.
		\end{equation}
	\end{lemma}
	
	\begin{proof}
		Summing the third equation of \eqref{eq:app-localrule} over $j\ge1$ gives
		\begin{equation}\label{eq:app-localvolume}
			V(T)-V(S)-V(W)+V(K)=b_0,
		\end{equation}
		because $\sum_{j\ge1}(b_{j-1}-b_j)=b_0$ and $W'_{j}-K'_{j}={v_j}$.
		This is also the identity for the sum of positive entries in
		\cite[equation~(2.12)]{IMSS}.
		
		Fix \(u,v\in\mathbb Z\) and put \(h=\lceil v/R\rceil\).
		For sufficiently large \(M\in R\mathbb Z_{>0}\), periodicity, interlacing and \eqref{eq:app-emptykernel} give
		\[
		\begin{aligned}
			&	V\bigl(\mathcal L(-M ,v)\bigr)
			=V\bigl(\mathcal L(-M +hR,{v-hR})\bigr)
			\le V\bigl(\mathcal L(-M +hR,0)\bigr)=0,\\
			&	V\bigl(\mathcal L(u,-M )\bigr)
			=V\bigl(\mathcal L(u-M ,0)\bigr)=0,\\
			&	V\bigl(\mathcal L(-M ,-M )\bigr)
			=V\bigl(\mathcal L(-2M ,0)\bigr)=0.
		\end{aligned}
		\]
		Summing \eqref{eq:app-localvolume} over the rectangle
		$[-M,u]\times[-M,v]$ gives
		\[
			\begin{aligned}
				\sum_{\substack{(x,y)\in(\mathbb Z+\frac12)^2\\-M<x<u,\ -M<y<v}}c([x,y])
				&=V\bigl(\mathcal L(u,v)\bigr)-V\bigl(\mathcal L(-M,v)\bigr)\\
				&\quad{}-V\bigl(\mathcal L(u,-M)\bigr)+V\bigl(\mathcal L(-M,-M)\bigr).
			\end{aligned}
			\]
		Letting $M\to\infty$  gives
		\begin{equation}\label{eq:app-southwestvolume}
			V\bigl(\mathcal L(u,v)\bigr)
			=
			\sum_{\substack{(x,y)\in(\mathbb Z+\frac12)^2\\x<u,\ y<v}}
			c([x,y]).
		\end{equation}
		
		{Since $\rho=\mathcal L(0,0)$ and $\Lambda=\mathcal L(R,0)$ are partitions,
			we apply the identity at} {$(u,v)=(0,0)$ and $(R,0)$}.
				All representatives of $u_{ab\ell}$ are
		\[
		\left(a-\frac12+dR,\
		b-\frac12-(\ell+1)R-dR\right),\qquad d\in\mathbb Z.
		\]
		Both coordinates are negative exactly when
		$-\ell\le d\le-1$, so there are precisely $\ell$ representatives. 
		The inequalities $x<R$ and $y<0$
		are equivalent to $-\ell\le d\le0$, giving $\ell+1$
		representatives. Applying
		\eqref{eq:app-southwestvolume} in these two cases and using
		$V(\rho)=|\rho|$ and $V(\Lambda)=|\Lambda|$ completes the proof.
	\end{proof}
	
	In particular, for $c\in\mathcal E_R$, Lemma~\ref{lem:app-parity}
	allows us to write $\mu=2\eta$ and $\kappa=2\pi$. Equations
	\eqref{eq:ext-innerenergy} and \eqref{eq:app-volumeidentities} give
	\begin{equation}\label{eq:app-energy}
		W(c)=\frac12|\rho|=D'(H)+|\pi|.
	\end{equation}

	%
	
	%

\section{Hall--Littlewood formulas and product identities}
	\label{sec:application}\label{sec:prod-section}
	
	We now restrict the results of IMSS to the environments constructed
	from the doubled arrays and intervals.  {The following proposition gives the restricted correspondence and the generating functions for these environments}.
	 Write $\mu(c)$ for the shape of the tableau $H$ corresponding to $c$ in \eqref{eq:ext-symmetricmap}.

	\begin{proposition}\label{prop:ext-bounded}
		Theorem~\ref{thm:ext-imss} restricts to a bijection
		\begin{equation}\label{eq:ext-restrictedmap}
			\mathcal E_R\longleftrightarrow
			\bigsqcup_{\eta\text{ a partition}}
			\operatorname{HWT}(2\eta,R)\times K_+(2\eta),
			\qquad c\longleftrightarrow(H,\pi),
		\end{equation}
		where the IMSS rigging is $\kappa=2\pi$. Under this bijection,
		\begin{equation}\label{eq:ext-statistics}
			N(c)=|\eta|,\qquad W(c)=D'(H)+|\pi|,\qquad
			n_a(c)=n_a(H),\qquad
			L_h(c)=2\sum_{j=1}^{h}\eta_j.
		\end{equation}
		For each partition $\eta$,
		\begin{equation}\label{eq:ext-fixedgf}
			\sum_{\substack{c\in\mathcal E_R\\\mu(c)=2\eta}}
			t^{W(c)}\prod_{a=1}^{R}x_a^{n_a(c)}
			=P_{2\eta}\!\left[\frac{X}{1-t};t\right].
		\end{equation}
		Consequently, for every integer $k\ge0$,
		\begin{equation}\label{eq:ext-boundedgf}
			\sum_{\substack{c\in\mathcal E_R\\L_1(c)\le2k}}
			u^{N(c)}t^{W(c)}\prod_{a=1}^{R}x_a^{n_a(c)}
			=\sum_{\eta_1\le k}u^{|\eta|}
			P_{2\eta}\!\left[\frac{X}{1-t};t\right].
		\end{equation}
		The variables $u,t,x_1,\ldots,x_R$ are commuting indeterminates{. The empty partition contributes $1$}.
	\end{proposition}
	
	\begin{proof}
		We first prove the bijection.
		The additional condition defining $\mathcal E_R$ is that every  $c_{aa\ell}$ is even. {By Lemma~\ref{lem:app-parity}, this is equivalent to both $\mu$ and $\kappa$ having even entries. Write $\mu=2\eta$ and $\kappa=2\pi$}. 
		
		For the reverse direction, take any
		$H\in\operatorname{HWT}(2\eta,R)$ and any $\pi\in K_+(2\eta)$.
		The inverse of \eqref{eq:ext-symmetricmap} sends $(H,2\pi)$ to a
		unique finite symmetric environment. The support condition in
		Theorem~\ref{thm:ext-imss} places its support in $C_R^{\prime-}$, and the reverse
		implication in \eqref{eq:app-parityiff} makes all $c_{aa\ell}$
		even. It therefore belongs to $\mathcal E_R$. This proves the 
		bijection \eqref{eq:ext-restrictedmap}.
		
		The identities for $L_h(c)$ and $n_a(c)$ in \eqref{eq:ext-statistics} follow
		from \eqref{eq:ext-shapecontent}. Summing the contents gives
		$2N(c)=|\mu|=2|\eta|$. The {identity for $W(c)$} is
		\eqref{eq:app-energy}.

        In \eqref{eq:ext-fixedgf}, the shape is fixed at $\mu(c)=2\eta$. By \eqref{eq:ext-restrictedmap}, the parameters
$H\in\operatorname{HWT}(2\eta,R)$ and $\pi\in K_+(2\eta)$  can be chosen independently. Using \eqref{eq:ext-statistics}, we obtain
\[
\begin{aligned}
&\sum_{\substack{c\in\mathcal E_R\\\mu(c)=2\eta}}
 t^{W(c)}\prod_{a=1}^{R}x_a^{n_a(c)}=\sum_{H\in\operatorname{HWT}(2\eta,R)}
       \sum_{\pi\in K_+(2\eta)}t^{D'(H)+|\pi|}x^H\\
&\quad=\bigg(\sum_{H\in\operatorname{HWT}(2\eta,R)}t^{D'(H)}x^H\bigg)
       \bigg(\sum_{\pi\in K_+(2\eta)}t^{|\pi|}\bigg).
\end{aligned}
\]
The first factor is $Q'_{2\eta}(X;t)$ by \eqref{eq:ext-energyhl} with $\mu=2\eta$.

		It remains to sum over the riggings $\pi$. Within a block of $m$ rows
		of the same length, write the corresponding entries of $\pi$ as
		$p_1\ge\cdots\ge p_m\ge0$, put $p_{m+1}=0$, and set
		$d_j=p_j-p_{j+1}$. The $d_j$ range independently over nonnegative
		integers, and $\sum_jp_j=\sum_{j=1}^{m}j d_j$. Different blocks contribute independently, so
		\begin{equation}\label{eq:ext-riggingsum}
			\sum_{\pi\in K_+(2\eta)}t^{|\pi|}
			=\prod_{r\ge1}\prod_{j=1}^{m_r(\eta)}\frac1{1-t^j}
			=\frac1{b_{2\eta}(t)}.
		\end{equation}
		Here $m_{2r}(2\eta)=m_r(\eta)$ and the {multiplicities of odd parts of}
		$2\eta$ are zero. Combining \eqref{eq:ext-riggingsum} with
		\eqref{eq:ext-energyhl} now gives
		\[
		\sum_{\substack{c\in\mathcal E_R\\\mu(c)=2\eta}}
		t^{W(c)}\prod_a x_a^{n_a(c)}
		=\frac{Q'_{2\eta}(X;t)}{b_{2\eta}(t)}
		=P_{2\eta}\!\left[\frac{X}{1-t};t\right],
		\]
		which proves \eqref{eq:ext-fixedgf}. Multiplying by $u^{|\eta|}$ and
		summing over $\eta_1\le k$ gives \eqref{eq:ext-boundedgf}, since
		$L_1(c)=2\eta_1$.
	\end{proof}

	\subsection{\texorpdfstring{Proofs of the main theorems}{Proofs of the main theorems}}
	
	\begin{proof}[Proof of Theorem~\ref{thm:intro-fixedshape}]
		Let $I$ be an interval multiset, let $\nu(I)$ be its ordinary RSK shape,
		and let $\mu$ be the IMSS shape of the folded environment $c_I$.
		The shape identity \eqref{eq:ext-shapecontent}, Theorem~\ref{thm:cyl-doubling}, and Proposition~\ref{prop:int-greene} give, for every $h\ge1$,
		\begin{equation*}
			\mu_1+\cdots+\mu_h
			=L_h(c_I)=2G_h(I)
			=2\bigl(\nu_1(I)+\cdots+\nu_h(I)\bigr).
		\end{equation*}
		Both partitions are padded with zeros, and the equality for $h=0$
		means $0=0$. Subtracting consecutive equalities yields
		\begin{equation}\label{eq:appmain-shape}
			\mu_h=2\nu_h(I)\quad(h\ge1),
			\qquad \mu=2\nu(I).
		\end{equation}
		
		Since the folding map is bijective, \eqref{eq:appmain-shape} identifies the interval multisets of shape $\nu$ with the environments of shape $2\nu$. For a fixed $\nu$, we use \eqref{eq:mod-foldstats} to specialize
		\eqref{eq:ext-fixedgf}. The statistics are
		\[
		\#I=N(c_I){=|\nu|},\qquad
		\sum_{[A,B]\in I}(A+B+\sigma)
		=\sigma N(c_I)+RW(c_I)+\sum_{a=1}^{R}(R-a)n_a(c_I).
		\]
		Make the substitutions
		\begin{equation*}
			t=q^R,\qquad x_a=q^{R-a}\quad(1\le a\le R).
		\end{equation*}
		\begingroup\setlength{\emergencystretch}{2em}
Every monomial $t^{W(c_I)}\allowbreak\prod_a x_a^{n_a(c_I)}$ hence becomes
		$q^{\sum_{[A,B]\in I}(A+B)}$. Multiplying \eqref{eq:ext-fixedgf} by
		$(zq^\sigma)^{|\nu|}$ consequently gives the  left side of \eqref{eq:intro-fixedshapegf}.
\par\endgroup
		
		On the right, the alphabet $X/(1-t)$ becomes
		\[
		\{q^{R-a+Rj}:1\le a\le R,\ j\ge0\}.
		\]
		Every nonnegative integer has a unique expression $Rj+r$ with
		$0\le r<R$. Then each of
		$1,q,q^2,\ldots$ occurs exactly once in this alphabet, showing that the right side is
		$(zq^\sigma)^{|\nu|}P_{2\nu}(1,q,q^2,\ldots;q^R)$, as asserted.
	\end{proof}
	
	\begin{proof}[Proof of Theorem~\ref{thm:mod-endpoints}]
		For $k=0$, both sides equal $1$.
		Let $k\ge1$ and choose an endpoint in \eqref{eq:mod-parameters}.
		The correspondence following \eqref{eq:int-pathmax} identifies the admissible arrays with
		interval multisets satisfying $G_1(I)\le k$. Greene's theorem gives $G_1(I)=\nu_1(I)$ 
		and shows that summing over $\nu_1\le k$
		gives \eqref{eq:mod-endpoint}.
	\end{proof}
	
	\subsection{The endpoint products and their character interpretation}
	
	\begin{proof}[Proof of Corollary~\ref{cor:intro-endpointproducts}]
		Assume first that $k\ge1$. We apply the Hall--Littlewood product evaluations of
		Griffin, Ono and Warnaar with the following four substitutions \cite[Theorems~1.1--1.3]{GOW}, with $m=k$ in their notation:
		\begin{align*}
			\begin{array}{c|c|c|c}
				\text{array and endpoint}&\text{GOW identity}&t&
				\text{factor multiplying }P_{2\nu}\\\hline
				A,(0^n,k)&(1.7\mathrm a)&q^{2n-1}&q^{|\nu|}\\
				A,(k,0^n)&(1.7\mathrm b)&q^{2n-1}&q^{2|\nu|}\\
				C,(0^n,k) \text{ or }(k,0^n)&(1.9)&q^{2n}&q^{|\nu|}\\
				D,(0^n,k)\text{ or }(k,0^n)&(1.10)&q^{2n-2}&q^{2|\nu|}
			\end{array}
		\end{align*}
		The first three evaluations require
		$m,n\ge1$, and the fourth requires $m\ge1,n\ge2$.  In every case the sum is over $\nu_1\le k$.
		Theorem~\ref{thm:mod-endpoints}, with $z=1$, supplies exactly the sum in the
		corresponding row.
		
		We record the resulting products in their endpoint form.
		When $p=q^{2k+2n+1}$, the two $A$ products are
		\begin{align*}
			Z^A_{0^n,k}(1,q)
			&=\frac{(p;p)_\infty^n}{(q;q)_\infty^n}
			\prod_{i=1}^{n}\theta(q^{k+i};p)
			\prod_{1\le i<j\le n}\theta(q^{j-i},q^{i+j-1};p),
			\\
			Z^A_{k,0^n}(1,q)
			&=\frac{(p;p)_\infty^n}{(q;q)_\infty^n}
			\prod_{i=1}^{n}\theta(q^i;p)
			\prod_{1\le i<j\le n}\theta(q^{j-i},q^{i+j};p).
		\end{align*}
		For $C$, put $u=q^{k+n+1}$ and $p=u^2$. Then
		\begin{align*}
			Z^C_{k,0^n}(1,q)=Z^C_{0^n,k}(1,q)
			&=\frac{(q^2;q^2)_\infty(u;u)_\infty(p;p)_\infty^{n-1}}
			{(q;q)_\infty^{n+1}}
			\prod_{i=1}^{n}\theta(q^i;u)\\
			&\quad\times\prod_{1\le i<j\le n}
			\theta(q^{j-i},q^{i+j};p).
		\end{align*}
		For $D$, with $p=q^{2k+2n}$, the product is
		\begin{equation*}
			Z^D_{k,0^n}(1,q)=Z^D_{0^n,k}(1,q)
			=\frac{(p;p)_\infty^n}{(q^2;q^2)_\infty(q;q)_\infty^{n-1}}
			\prod_{1\le i<j\le n}\theta(q^{j-i},q^{i+j-1};p).
		\end{equation*}
		
		The endpoint specializations in Conjecture~\ref{conj:intro-productconj} are
		\[
		\gamma_i=
		\begin{cases}
			0,&\mathbf k=(k,0^n),\\
			k,&\mathbf k=(0^n,k),
		\end{cases}
		\qquad 1\le i\le n,
		\]
		with parameters
		\[
		\begin{array}{c|l}
			A & p=q^{2k+2n+1},\\
			C & u=q^{k+n+1},\quad p=u^2=q^{2k+2n+2},\\
			D & p=q^{2k+2n}.
		\end{array}
		\]
		
		Reversing the indices and using $\theta(x;p)=\theta(p/x;p)$ identifies the theta factors with those in \eqref{eq:intro-conjA}--\eqref{eq:intro-conjD} at the stated endpoints.
		For type $C$, we have applied the fact $(u;p)_\infty(p;p)_\infty=(u;u)_\infty$ and $(q;q^2)_\infty(q^2;q^2)_\infty=(q;q)_\infty$.

		Finally, KRTW's character evaluations, recalled in
		Section~\ref{sec:intro-conjectures}, identify these products with
		$\phi_X(\chi_{\Lambda^X(\mathbf k)})$.
		For $k=0$, the array is empty and the highest weight is zero, so the
		normalized character is $1$. The proof is finished.
	\end{proof}
	

\Needspace{11\baselineskip}
\section*{Declarations}

\noindent\textbf{Funding.}
This work was supported by the National Natural Science Foundation of China
(Grant No.~12071235) and the Fundamental Research Funds for the Central
Universities of China (Grant Nos.~63261129 and~63261210).

\par\noindent\textbf{Competing interests.}
The author declares no competing interests.

\par\noindent\textbf{Data availability.}
No datasets were generated or analysed during this study.

\par\noindent\textbf{Use of AI.}
The author used GPT-6 Pro (OpenAI) to assist in applying the periodic column RSK correspondence of IMSS to carry  out the resulting calculations of Hall--Littlewood functions. OpenAI Codex assisted with preparing the figures and polishing the manuscript. The author takes responsibility for the submitted work.

\end{document}